\documentclass[11pt,reqno]{amsart}
\usepackage[margin=1.12in]{geometry}
\usepackage{amsmath,amssymb,amsthm,amscd,mathrsfs,mathtools}
\usepackage{microtype}

\usepackage[colorlinks=true,linkcolor=blue,citecolor=blue,urlcolor=blue]{hyperref}

\usepackage[capitalise,noabbrev]{cleveref}

\usepackage[dvipsnames]{xcolor}

\numberwithin{equation}{section}

\newtheorem{theorem}{Theorem}[section]
\newtheorem{proposition}[theorem]{Proposition}
\newtheorem{lemma}[theorem]{Lemma}
\newtheorem{corollary}[theorem]{Corollary}
\newtheorem{definition}[theorem]{Definition}
\theoremstyle{remark}
\newtheorem{remark}[theorem]{Remark}
\AddToHook{env/proposition/begin}{\crefalias{theorem}{proposition}}
\AddToHook{env/lemma/begin}{\crefalias{theorem}{lemma}}
\AddToHook{env/corollary/begin}{\crefalias{theorem}{corollary}}
\AddToHook{env/definition/begin}{\crefalias{theorem}{definition}}
\AddToHook{env/remark/begin}{\crefalias{theorem}{remark}}
\newcommand{\C}{\mathbb C}
\newcommand{\R}{\mathbb R}
\newcommand{\Z}{\mathbb Z}
\newcommand{\Fp}{\mathbb F_p}
\newcommand{\PP}{\mathbb P}
\newcommand{\cM}{\mathcal M}
\newcommand{\cH}{\mathcal H}
\newcommand{\cQ}{\mathcal Q}
\newcommand{\Q}{\mathbb Q}
\newcommand{\cT}{\mathcal T}
\newcommand{\cA}{\mathcal A}
\newcommand{\POm}{\mathbb P\Omega}
\newcommand{\PTOm}{\mathbb P\mathcal T\Omega}
\newcommand{\connC}{\mathbb{P}\mathcal{T}^{\circ}}
\newcommand{\PH}{\mathbb P\mathcal H}
\newcommand{\PQ}{\mathbb P\mathcal Q}
\DeclareMathOperator{\PConf}{PConf}
\DeclareMathOperator{\ord}{ord}
\DeclareMathOperator{\cd}{cd}
\DeclareMathOperator{\id}{id}
\DeclareMathOperator{\odd}{odd}
\DeclareMathOperator{\GL}{GL}

\newcommand{\F}{\mathbb F}
\newcommand{\cO}{\mathcal O}
\DeclareMathOperator{\Br}{Br}
\DeclareMathOperator{\Div}{div}
\newcommand{\cE}{\mathcal E}
\DeclareMathOperator{\Pic}{Pic}
\DeclareMathOperator{\Mod}{Mod}
\DeclareMathOperator{\Conf}{Conf}
\DeclareMathOperator{\im}{Im}
\newcommand{\av}{\mathbf w}
\newcommand{\cJ}{\mathcal J}
\newcommand{\cU}{\mathcal U}
\newcommand{\cY}{\mathcal Y}
\newcommand{\tcJ}{\widetilde{\cJ}}
\newcommand{\Ho}[1]{\operatorname{H}_{#1}}
\newcommand{\coHo}[1]{\operatorname{H}^{#1}}
\newcommand{\unic}{Y}
\newcommand{\uniu}{U}
\newcommand{\on}[1]{\operatorname{#1}}
\newcommand{\surfk}{\mathbf S_\mu}

\title[Non-asphericity of strata of differentials]{Non-asphericity of strata of Abelian differentials: fundamental groups and Smith theory}
\author{Dawei Chen}
\address{Department of Mathematics, Boston College, Chestnut Hill, MA 02467, USA}
\email{dawei.chen@bc.edu}

\author{Jingyin Huang}
\address{Department of Mathematics, The Ohio State University,
231 W. 18th Ave, Columbus, OH 43210}
\email{huang.929@osu.edu}

\author{Yu Qiu}
\address{Yau Mathematical Sciences Center and Department of Mathematical Sciences, Tsinghua University, 100084 Beijing, China \& Beijing Institute of Mathematical Sciences
and Applications, Yanqi Lake, Beijing, China}
\email{yu.qiu@bath.edu}

\author{Fei Yu}
\address{School of Mathematical Sciences, Zhejiang University, Hangzhou, 310058, China}
\email{yufei@zju.edu.cn}

\date{\today}
\begin{document}
\raggedbottom
\begin{abstract}
We prove that the principal stratum of holomorphic Abelian differentials is not an orbifold
$K(\pi, 1)$ for every $g \ge 3$. We provide two proofs using Abel--Jacobi coverings and Smith theory, respectively.
We also show that, for $g \ge 7$, its orbifold fundamental group has infinite-dimensional rational homology in
degree $2g - 2$, hence is not of type $\operatorname{FP}_{2g - 2}(\mathbb Q)$. Moreover, the principal
strata have $2$-torsion in infinitely many higher homotopy groups. Further applications give
non-aspherical Abelian and quadratic strata, stability spaces, and discriminant complements of Gorenstein curve singularities.
In particular, our results provide counterexamples to the Kontsevich--Zorich conjecture on strata of Abelian differentials and
K.~Saito's conjecture on deformations of complete intersection singularities.
\end{abstract}
\maketitle
\setcounter{tocdepth}{1}
\tableofcontents
\enlargethispage{3pt}

\section{Introduction}\label{sec:intro}

Strata of Abelian differentials parametrize holomorphic one-forms on Riemann surfaces with prescribed orders of zeros. Integrating a
nonzero differential away from its zeros endows the surface with a \emph{translation structure} and hence a flat
metric with conical singularities whose angles are determined by the zero orders. The action of $\GL_2^+(\R)$ on the
translation charts connects this viewpoint with the dynamics of flat surfaces. From an algebro-geometric
viewpoint, the projectivized strata parametrize canonical divisors of prescribed multiplicities. Thus strata of differentials
can be studied through flat geometry and dynamics as well as the geometry of curves and their moduli spaces.
These viewpoints also naturally generalize to strata of meromorphic and $k$-differentials.
We refer to \cite{Zorich2006, Wright2015, Filip2024, ChenYuSurvey} for introductions and further references.

Over the past few decades, substantial progress has been made in understanding the geometry and dynamics of strata of differentials.
Some major developments include the classification of their connected components
\cite{KZ03, Lanneau2008, Boissy2015, ChenGendron22}, the description of $\GL_2^{+}(\R)$-orbit closures \cite{EMM2015}, compactifications
of strata \cite{BCGGM2018, BCGGM19, BCGGM2026}, and computations of volumes and intersection numbers \cite{EO2001, CMSZ2020}.
There has also been recent progress on their fundamental groups and cohomology \cite{CalderonSalter2023, Salter2025, ChenLarson2026, Tosteson2026}.
Nevertheless, much of the topology of strata remains unknown, particularly their higher homotopy groups.

A fundamental question is whether strata of differentials are aspherical. The moduli space $\cM_{g, n}$ of pointed
curves is an orbifold $K(\pi, 1)$, since its orbifold universal cover is the contractible Teichm\"uller space.
Motivated by this analogy, Kontsevich and Zorich conjectured that every connected component of a stratum
of holomorphic Abelian differentials is an orbifold $K(\pi, 1)$, with fundamental group commensurable with a mapping
class group \cite{KZ97}. The $K(\pi, 1)$ property is known for hyperelliptic components and several low-genus
components, some of which are related to finite-type Artin groups \cite{LM14, Giannini2024, Giannini2025, ChenYu}.
The first known non-aspherical strata of differentials were found in the authors' previous work \cite{CHQY26} for genus-one
meromorphic differentials with at least four zeros or at least four poles, but this did not yet settle the original
conjecture for strata of holomorphic differentials.

In this paper we disprove the Kontsevich--Zorich conjecture for a number of strata of holomorphic
differentials and obtain many further results on their fundamental groups and higher homotopy.
We give two independent approaches. The first uses Abel--Jacobi coverings of symmetric products of curves, together with
recent results of Salter on fundamental groups of strata with many simple zeros. It proves non-asphericity
of principal strata of holomorphic differentials in genus at least seven and detects infinite-dimensional rational homology in the fundamental groups.
This yields a number of consequences for the asymptotic geometry of these groups.
The second uses canonical cyclic covers of
$k$-differentials and Smith theory. It establishes non-asphericity of principal strata of holomorphic differentials
in genus at least three, detects torsion in infinitely many higher homotopy groups, and extends to many other families of
differentials and related moduli spaces.
This gives counterexamples to a conjecture attributed to K.~Saito about deformation spaces of positive-dimensional complete intersection singularities.

In what follows we state the main results and explain the key ideas.
Let $\cH_g(\kappa)$ denote the locus of Abelian
differentials of signature $\kappa$, and let $\PP\cH_g(\kappa)$ be its projectivization. As usual, when this locus is
disconnected, we regard each connected component as a stratum. Our first main result concerns the principal stratum of holomorphic Abelian
differentials, whose zeros are all simple.

\begin{theorem}\label{thm:intro-principal}
For every $g \ge 3$, the principal stratum $\PH_g(1^{2g - 2})$ is not an orbifold $K(\pi, 1)$.
Its orbifold universal cover has nonzero reduced $\F_2$-homology. Moreover, its orbifold higher homotopy
groups contain $\Z / 2\Z$ in infinitely many degrees.
\end{theorem}

The same non-asphericity and higher-homotopy conclusions hold for the unprojectivized principal stratum.
Indeed, the $\C^*$-bundle relating
these spaces induces isomorphisms on homotopy groups in degrees at least three; compare \cite[the discussion following Theorem~1.1]{CHQY26}.

The genus bound in \cref{thm:intro-principal} is sharp. In genus two the principal stratum
$\PH_2(1, 1)$ is hyperelliptic; its points correspond to six branch points and one additional point on the quotient sphere.
Thus it is, up to a finite quotient, $\cM_{0, 7}$ and hence an orbifold $K(\pi, 1)$.

\subsection{The first approach}
In \cref{part:1}, for $g \ge 7$, we give a geometric proof of the non-asphericity assertion in \cref{thm:intro-principal}.
This approach also yields a result about the fundamental group itself.

\begin{theorem}\label{thm:intro-group}
Let $g \ge 7$, and define
\[
\Gamma_g \coloneqq \pi_1^{\mathrm{orb}}\bigl(\PH_g(1^{2g - 2})\bigr).
\]
Then
\[
\dim_{\Q}\Ho{2g - 2}(\Gamma_g;\Q) = \infty.
\]
In particular, $\Gamma_g$ is not of type $\on{FP}_{2g - 2}(\Q)$.
\end{theorem}

\Cref{thm:intro-group} gives an obstruction intrinsic to the fundamental group, rather than to the particular space realizing it.  Recall that $\on{FP}_n(\Q)$ is the homological analogue of the existence of a classifying space with a finite $n$-skeleton. In particular, a group of type $\on{FP}_n(\Q)$ has finite-dimensional rational homology through degree $n$. Thus \cref{thm:intro-group} shows that $\Gamma_g$, and every finite-index subgroup of $\Gamma_g$, fails this finiteness property.
More precisely, every CW classifying space for
any finite-index subgroup of $\Gamma_g$ must have infinitely many cells in degree $2g - 2$.

In particular, this distinguishes the fundamental groups of principal strata from ordinary mapping class groups.
Ordinary mapping class groups have type $\on{FP}_\infty(\Z)$, for example, from their finite virtual classifying spaces \cite{Harer1986, JiWolpert2009}.

Recall that two groups are \emph{commensurable} if they have isomorphic finite-index subgroups. Since homological
finiteness properties are invariant under passage to finite-index subgroups, $\Gamma_g$ is not commensurable with any mapping
class group of a finite-type surface. Thus \cref{thm:intro-group} also disproves the commensurability prediction in the Kontsevich--Zorich
conjecture for principal strata in genus at least seven.

 By Calderon--Salter and Salter \cite{CalderonSalter2023, Salter2025}, $\Gamma_g$ is nevertheless isomorphic to a
\emph{framed mapping class group}: the stabilizer of a framing in the mapping class group of a punctured surface.
Such a stabilizer has infinite index in the ambient ordinary mapping class group.

The failure of $\on{FP}_{2g - 2}(\Q)$ has further consequences for the asymptotic geometry of $\Gamma_g$. By Alonso's theorem \cite{Alonso1992},
$\Gamma_g$ is not combable, in contrast to mapping class groups, which are automatic \cite{Mosher1995}, hence combable.  We
emphasize combability because it isolates a basic feature
shared by several richer geometric structures subsequently developed on mapping class groups.
Moreover, results on the topology of asymptotic cones \cite{Riley2003} imply that at least one asymptotic cone of $\Gamma_g$ is not contractible.
This rules out coarse median structures \cite{Bowditch2013, Bowditch2016}, while such structures exist for ordinary mapping class groups.
 We discuss these consequences and their precise formulations in \cref{sec:groups}.

The first approach also gives non-asphericity results for canonical divisors on a fixed general curve. For a partition
$\kappa = (k_1, \ldots, k_m)$ of $2g - 2$, let $|K_C|_\kappa$ denote the locus of canonical divisors with distinct support
points and multiplicities prescribed by $\kappa$. Following Salter \cite{Salter2025}, let $r$ be the number of entries of $\kappa$
greater than one, and define
\[
 d(\kappa) \coloneqq \sum_{k_i \ge 2}k_i.
\]
\begin{proposition}\label{prop:intro-fixed-curve}
Let $C$ be a general curve of genus $g$. If
\[
 g \ge d(\kappa) + \max\{r + 4,7\},
\]
then $|K_C|_\kappa$ is not a $K(\pi, 1)$.
\end{proposition}

The proof of \cref{prop:intro-fixed-curve} uses Salter's identification of the fundamental group of $|K_C|_\kappa$
with the kernel of a weighted Abel--Jacobi homomorphism. If $|K_C|_\kappa$ were aspherical, the corresponding
covering of a configuration space would have finite CW homotopy type. The homotopy fibration over the Jacobian would then force the
configuration space to have zero Euler characteristic, contrary to its explicit nonzero value. Unlike the argument for \cref{thm:intro-group},
this proof does not require a middle-dimensional homology calculation.

\smallskip
We outline the argument in \cref{part:1}. For a fixed smooth curve $C$ of genus $g$, let $\unic = \widetilde{C^{(2g - 2)}}$
be the universal cover of its symmetric product of degree $2g - 2$, and denote by $\uniu \subset \unic$ the inverse image of the locus
of reduced divisors. The space $\uniu$ is aspherical. By the work of B\"okstedt--Rom\~ao \cite{BokstedtRomao2014} and a relative
homology estimate, the image of
\[
\Ho{2g - 2}(\uniu;\Q) \longrightarrow \Ho{2g - 2}(\unic;\Q)
\]
is infinite-dimensional. On the other hand, the Teichm\"uller-marked principal stratum maps naturally to $\uniu$ via its zero divisors.
Salter's results \cite[Theorem~A and \S6]{Salter2025} show that this map induces a fundamental-group isomorphism for $g \ge 7$.
If the principal stratum were aspherical, the map would be a homotopy equivalence. But its composition with
$\uniu \hookrightarrow \unic$ extends over the projectivized Hodge bundle, which has the homotopy
type of $\PP^{g - 1}$, forcing the image in degree-$(2g - 2)$ homology to have dimension at most one. This proves non-asphericity directly.

For the group homology assertion, we let $C$ vary. The canonical linear system $|K_C| \cong \PP^{g - 1}$
has disjoint lifts $F_\alpha$ in $\unic$, indexed by $\alpha \in \Ho{1}(C;\Z)$, with
\[
[F_\alpha]\cdot[F_\beta] = (-1)^{g - 1}\delta_{\alpha\beta}.
\]
Their classes yield an equivariant direct summand of the middle homology of $\unic$.
The mapping class group has infinitely many orbits on the period lattice, distinguished by the divisibility
of nonzero vectors, so infinitely many classes survive after taking \emph{monodromy coinvariants}. For $g \ge 7$, the group extension
\[
1 \longrightarrow K_g \longrightarrow \Gamma_g
\longrightarrow \Mod_g \longrightarrow 1
\]
then allows us to pass to the homology of $\Gamma_g$ by the Lyndon--Hochschild--Serre spectral sequence.
Here $K_g$ is the kernel of the Abel--Jacobi homomorphism on the surface braid group, which records the total homology
class traced by the braid strands. In particular, $K_g$ itself is not of type $\on{FP}_{2g - 2}(\Q)$. The lower-degree finiteness
needed in the spectral sequence follows from \cite{Kuckuck2014}.

\subsection{The second approach}
In \cref{part:2}, our second approach gives a numerical
criterion for non-asphericity of Abelian strata containing
canonical covers of genus-one differentials. It relies on our previous work \cite{CHQY26} on non-asphericity
of genus-one strata and provides a route to extending the non-asphericity property in genus one to higher genus via Smith theory.

Recall that
a primitive $k$-differential $\xi$ on a curve $C$ determines
a connected canonical cyclic cover
\[
\pi\colon\widehat C \longrightarrow C,
\qquad
\pi^*\xi = \omega^k,
\]
where $\omega$ is an Abelian differential. As $\xi$ varies
in a connected component of a $k$-differential stratum,
its canonical covers lie in a single connected component
of an Abelian stratum. We prove the following.

\begin{theorem}[Genus-one criterion]
\label{thm:intro-numeric}
Let $k = p^a$ be a prime power, and let
$\mu = (w_1, \ldots, w_s)$ be a genus-one signature of
nonzero integers satisfying
\begin{gather*}
 \sum_i w_i = 0,\qquad\gcd(w_1,\ldots,w_s) = 1,\qquad \max\{\#\{i:w_i > 0\},\#\{i:w_i < 0\}\} \ge 4.
\end{gather*}
For every connected component of the stratum of
$k$-differentials of signature $\mu$, let $H$ be the
connected component of the unprojectivized Abelian
stratum containing its canonical covers. Then the
orbifold universal cover of $\PP H$ has nonzero reduced
$\Fp$-homology, and its orbifold higher homotopy groups
contain $\Z / p\Z$ in infinitely many degrees.
\end{theorem}

The genus and signature of the canonical covers are determined by the standard formulas of \cite{BCGGM19}. In particular, for
$k = 2$, the genus-one quadratic signature
\[
\mu = (2^{g - 1};-1^{2g - 2})
\]
gives the principal stratum of holomorphic Abelian differentials in genus $g$. \Cref{thm:intro-numeric} therefore proves \cref{thm:intro-principal}
for every $g \ge 3$.

\smallskip
\noindent
\textbf{Applications to non-asphericity of stability spaces.}
The criterion of \cref{thm:intro-numeric} also yields non-aspherical strata of holomorphic and meromorphic Abelian differentials with
other signatures (\cref{subsec:holomorphic-app,subsec:meromorphic-app}). Intermediate canonical
covers yield similar results for higher-order differentials. In particular, quartic differentials on elliptic curves produce
non-aspherical quadratic strata
\[
    \PQ_g(1^{4g - 4 + t};-t)\qquad (g \ge 3,\ t \ge 3\text{ odd}),
\]
whose higher homotopy groups contain $2$-torsion in infinitely many degrees (\cref{cor:quadratic-high}).
Through the correspondences of \cite{BridgelandSmith2015, HaidenKatzarkovKontsevich2017},
cf.~\cite{KQ20}, these results give non-aspherical distinguished components of spaces of Bridgeland stability conditions on the
associated $3$-Calabi-Yau categories and topological Fukaya categories (\cref{subsec:quadratic}).

\smallskip
\noindent
\textbf{Applications to non-asphericity of discriminant complements.}
Further applications concern the seven nonvarying holomorphic Abelian components listed in \labelcref{eq:nonvarying-table}, including
\[
\PH_3(2,2)^{\mathrm{odd}},\qquad
\PH_4(6)^{\mathrm{odd}},\qquad
\PH_5(8)^{\mathrm{even}}.
\]
Their relation to Gorenstein singularities with $\mathbb G_m$-action \cite{ChenYu} leads to corresponding results
for deformation spaces of curve singularities. A longstanding question in singularity theory asks whether the complement of
the discriminant in the miniversal deformation space of a positive-dimensional isolated complete intersection
singularity is aspherical. This question, often attributed to K.~Saito \cite[p.~26]{Arnold1993}, belongs to a broader circle
of conjectures discussed by Looijenga \cite{Looijenga1978} and \cite[p.~185]{Looijenga1984}.
In particular, we prove non-asphericity for the discriminant complements of the miniversal deformations of $T_7$, $W_8$, $Z_9$,
and $Z_{10}$ (\cref{cor:singularities}), giving counterexamples to this expected $K(\pi, 1)$ property.

\medskip

For the proof of Theorem~\ref{thm:intro-numeric}, we use the following version of Smith theory:
if a finite $p$-group acts smoothly on a finite-dimensional $\Fp$-acyclic manifold, then its fixed locus is $\Fp$-acyclic.

Instead of working with the strata themselves, we consider the corresponding Teichm\"uller-marked components
(or simply marked components), which are infinite-sheeted covers of the strata. In the first step, building on our
earlier work \cite{CHQY26}, we show that the numerical
assumptions in the theorem imply that \emph{each connected cover} of the corresponding genus-one Teichm\"uller-marked component has
nontrivial reduced $\Fp$-homology.

In the second step, we fix a topological canonical
cyclic cover $\widehat S \to S$, where $S$ is a torus. Its deck
group $G$ acts on the corresponding Teichm\"uller-marked component $X$ of the
projectivized Abelian stratum with reference surface $\widehat S$.
Using the fixed locus result for marked curves
\cite[Lemma~6.6]{Servan26} and keeping track of the $G$-action on $X$, we identify the marked genus-one component
from the first step with a connected component of the $G$-fixed locus in $X$.

Suppose that the orbifold universal cover of $X$ were
$\Fp$-acyclic. The $G$-action on $X$ lifts to an action on
the universal cover. Smith theory then implies that its
fixed locus is $\Fp$-acyclic. However, this fixed locus is a connected cover of the genus-one component from the first step, a contradiction.

\medskip

Although the two approaches in \cref{part:1,part:2}
share an emphasis on covering spaces naturally associated with differentials, we point out that their obstructions to
asphericity are different. The first compares the homology of a stratum with that of an aspherical Abel--Jacobi covering and
uses monodromy to detect infinite-dimensional rational homology intrinsic to the fundamental group. The second uses fixed loci of cyclic
actions to detect mod-$p$ homology of universal covers and, consequently, nontrivial higher homotopy. Neither conclusion formally implies the other.
Together they show that the topology of strata of differentials differs from that of moduli spaces of curves in two distinct and complementary ways.

\medskip

\subsection*{Organization of the article.}\Cref{part:1} develops the Abel--Jacobi approach: \cref{sec:AJ} studies coverings of symmetric products of curves and the relevant homological estimates; \cref{sec:geometric} gives the geometric proof of non-asphericity of principal strata and the Euler characteristic argument for canonical divisors on a fixed general curve; and \cref{sec:groups} proves the infinite-dimensionality of group homology and discusses its geometric group-theoretic consequences. \Cref{part:2} develops the Smith-theoretic approach: \cref{sec:fixed} identifies loci of canonical covers of $k$-differentials with fixed components of cyclic actions on Teichm\"uller-marked strata; \cref{sec:elliptic} establishes the covering-stable genus-one obstruction; \cref{sec:smith} applies Smith theory and proves the genus-one criterion; and \cref{sec:applications} gives applications to holomorphic and meromorphic strata, quadratic strata and stability manifolds, nonvarying strata, and deformation spaces of curve singularities.

\subsection*{AI usage disclosure}

This work is Stage 2.0 of our project AAA (Abelian differentials, Asphericity, and AI), a continuing AI-assisted
investigation of the $K(\pi, 1)$-problem of strata of differentials and related questions. It grew out of extensive discussions
between the authors and ChatGPT.

In our previous work \cite{CHQY26}, we established non-asphericity of certain genus-one strata using a fibration structure.
No analogous fibration is apparent in higher genus, but Salter's work \cite{Salter2025} provided a potential structural substitute
for strata with many simple zeros. At the authors' request, ChatGPT investigated the corresponding fiber-like spaces and proposed an
Euler characteristic argument, which became our fixed-curve result in Proposition~\ref{prop:fixed-euler} in Part~\ref{part:1}.
Extending this idea to the entire stratum was considerably more difficult.

The authors then directed ChatGPT to pursue two approaches in parallel: finding a direct homotopical obstruction and establishing
infinite-dimensional homology of the fundamental group. After several weeks, the latter approach led to an approximately $25$-page
computation involving twisted cohomology. Through further discussions and careful examination, the authors identified its underlying
geometric mechanism and simplified the non-asphericity argument to about two pages. An independently
written account of this shorter proof was subsequently provided to ChatGPT for feedback.

Unexpectedly, this prompted ChatGPT to propose a different approach based on Smith theory, as presented in \cref{part:2}.
The authors carefully examined and refined the argument, particularly its treatment of covering
constructions, markings, and fixed loci. The authors also suggested extending the initial double-cover construction to general \(k\)-differentials
and investigating intermediate canonical covers. These directions led to further applications to meromorphic
strata, quadratic strata, stability spaces, and  nonvarying strata. In examining the relevant literature, the authors found a closely
related fixed-locus result in \cite[Lemma~6.6]{Servan26}, where earlier work is also cited.

Meanwhile, a parallel AI-assisted project investigated the discriminant complements associated with
the singularities \(T_7\) and \(W_8\). Earlier attempts by ChatGPT had incorrectly claimed asphericity, relying on
unjustified arguments about assembling aspherical pieces. Following the emergence of the Smith-theoretic method,
the authors suggested applying it to these singularities instead. This led to non-asphericity results, and the two projects were eventually merged.

Throughout this entire process, the authors formulated the questions, supplied guidance and
references, proposed extensions, evaluated and revised AI-generated arguments, and prepared the final exposition.
The authors take full responsibility for the results of the paper. Although the originality is largely due to
AI, the core arguments rely crucially on several existing results. The authors hope this point has been addressed clearly throughout the paper.

Upon the completion of this paper, the authors and Ruocheng Yang have also obtained, with the assistance of AI,
preliminary proofs of non-asphericity for all non-hyperelliptic strata of Abelian differentials in large genus.
Some of the arguments are substantially different from those developed in this paper.
The authors and Yang are currently
examining the details and developing a fuller understanding of the related methods. We intend to present these
results in the next stage once the verification is complete.

\subsection*{Acknowledgements}
The authors thank Giovanni Forni, Zhe Han, Eduard Looijenga, Nick Salter, Ruocheng Yang, and Anton Zorich for their interest and
helpful communications. The authors also thank Zhejiang University for hosting the AAA conference ``Asphericity,
Arrangements, and AI'' in July 2026, which centered on Stage 1.0 of our project \cite{CHQY26}. The discussions there helped shape the present work.

During the preparation of this work, D.C. was supported by the Simons Foundation's Travel Support for Mathematicians; J.H.
was supported by a Sloan Fellowship and NSF grant DMS-2305411; Y.Q. was supported by the National Natural Science Foundation
of China under grant 12425104; and F.Y. was supported by the Fundamental Research Funds for the Central Universities under grant 226-2024-00136.

\part{Geometry and fundamental groups of principal strata}
\label{part:1}

\section{Abel--Jacobi coverings and their homology}\label{sec:AJ}

Throughout \cref{part:1}, homology and cohomology have rational coefficients unless indicated otherwise. For an orbifold we
use its orbifold fundamental group and classifying space. Fix a smooth complex projective curve $C$ of genus $g \ge 2$.
Write $C^{(m)}$ for its $m$th symmetric product. The unordered configuration space
\[
 B \coloneqq \Conf_{2g - 2}(C) \subset C^{(2g - 2)}
\]
is the locus of reduced effective divisors. We use $\PConf_m(C)$ for the corresponding ordered configuration space.

Define $\unic \coloneqq \widetilde{C^{(2g - 2)}}$, and denote its universal covering map by $q_Y\colon \unic \to C^{(2g - 2)}$. Let
\begin{gather*}
 \uniu \coloneqq q_Y^{-1}(B),\\
 q_U \coloneqq q_Y|_{\uniu}\colon \uniu \longrightarrow B.
\end{gather*}
The spaces $B$ and $\uniu$ are connected. By the theorem of Fadell--Neuwirth \cite{FadellNeuwirth1962}, $B$ is aspherical,
and so is its cover $\uniu$. We recall the following two facts about the homology of $\unic$ and $\uniu$.

\begin{lemma}[B\"okstedt--Rom\~ao]\label{lem:BR}
For $2 \le m \le 2g - 2$, the group $\Ho{m}(\widetilde{C^{(m)}};\Z)$ is free abelian and not finitely generated. In particular,
\[
\dim_{\Q}\Ho{2g - 2}(\unic;\Q) = \infty.
\]
\end{lemma}
\begin{proof}
This is \cite[Corollary~4.10]{BokstedtRomao2014}.
\end{proof}

The next lemma compares the homology of $\unic$ with that of the discriminant complement $\uniu$.

\begin{lemma}\label{lem:relative-finite}
For $\uniu \subset \unic$ as above,
\begin{gather*}
 \dim_{\Q}\Ho{i}(\uniu;\Q) < \infty\quad(i < 2g - 2),\\
 \dim_{\Q}\Ho{2g - 2}(\unic,\uniu;\Q) < \infty.
\end{gather*}
\end{lemma}
\begin{proof}
Fix $x_0 \in C$, and denote $\Pic^0(C)$ by $J_C$. For positive integers $w_1, \ldots, w_m$, consider
the \emph{weighted Abel--Jacobi map} associated with $\av = (w_1, \ldots, w_m)$:
\[
 \begin{array}{rcl}
  \on{AJ}_{\av}\colon C^m & \longrightarrow & J_C,\\[2pt]
  (x_i) & \longmapsto &
   \displaystyle\cO_C\!\left(\sum_{i = 1}^m w_i(x_i - x_0)\right).
 \end{array}
\]
Let $\widetilde J_C \to J_C$ be the universal covering, and define
\[
 M_{\av} \coloneqq C^m \times_{J_C}\widetilde J_C.
\]
The induced homomorphism on fundamental groups is
\[
 \begin{array}{rcl}
  \phi_{\av}\colon\pi_1(C)^m & \longrightarrow & \Ho{1}(C;\Z),\\[2pt]
  (\gamma_i) & \longmapsto & \displaystyle\sum_i w_i[\gamma_i].
 \end{array}
\]
Its image is $\gcd(w_1, \ldots, w_m)\Ho{1}(C;\Z)$, so $M_{\av}$ has finitely many components.
Each component is a $K(P_{\av}, 1)$, where $P_{\av} = \ker\phi_{\av}$, because $C^m$ is aspherical.

For $m \ge 2$, the projection of $P_{\av}$ onto the factors other than the $j$th has image
\[
 \left\{(\gamma_i)_{i \ne j}:\
 \sum_{i \ne j}w_i[\gamma_i] \in w_j\Ho{1}(C;\Z)\right\},
\]
which has finite index. Furthermore,
\[
 P_{\av} \cap \pi_1(C)_j=[\pi_1(C),\pi_1(C)],
\]
so the quotient of each factor projection by this intersection is abelian. Each projection
$\operatorname{pr}_j(P_{\av})$ has finite index in $\pi_1(C)$. Replacing the factors by these images makes
$P_{\av}$ a subdirect product. Thus $P_{\av}$ is of type $F_{m - 1}$ by \cite[Corollary~6.5]{Kuckuck2014}. It follows that
\begin{equation}\label{eq:weighted-low}
 \dim_{\Q}\Ho{i}(M_{\av};\Q) < \infty\qquad(i < m).
\end{equation}
For $m = 1$, this only concerns $\Ho{0}$ and is immediate.

More generally, let $V \subset M_{\av}$ be obtained by deleting the inverse images of any collection of coordinate diagonals in $C^m$. We claim that
\begin{equation}\label{eq:weighted-relative}
 \begin{gathered}
  \dim_{\Q}\Ho{i}(V;\Q) < \infty\quad(i < m),\\
  \dim_{\Q}\Ho{i}(M_{\av},V;\Q) < \infty\quad(i \le m).
 \end{gathered}
\end{equation}
We use double induction on $m$, and then on the number of deleted diagonals. When no diagonal is
deleted, the assertion follows from \labelcref{eq:weighted-low}, which covers the $m = 1$ case. Suppose it holds for $V$,
and delete one further diagonal $D \subset V$ to obtain $W = V\setminus D$. The diagonal $D$ is
a smooth closed complex hypersurface of $V$. On $D$ the two coincident coordinates contribute a single weight
equal to their sum. This identifies $D$ with a weighted cover in $m - 1$ coordinates, with the previously deleted diagonals omitted. Thus, by induction,
\[
\dim_{\Q}\Ho{j}(D;\Q) < \infty\qquad(j < m - 1).
\]
The oriented Thom isomorphism gives
\[
 \Ho{i}(V,W;\Q) \cong \Ho{i - 2}(D;\Q),
\]
which is finite-dimensional for $i \le m$. The long exact sequences of $(V, W)$ and of the triple
$W \subset V \subset M_{\av}$ establish \labelcref{eq:weighted-relative} for $W$.

We now take $m = 2g - 2$, $\av = (1, \ldots, 1)$, and delete all coordinate diagonals.
The symmetric group $\mathfrak S_{2g - 2}$
acts on the resulting pair $(M_{\mathbf 1}, V)$, with quotient $(\unic, \uniu)$. Indeed, the Abel--Jacobi map $C^{(2g - 2)} \to J_C$
induces an isomorphism on fundamental groups for $2g - 2 \ge 2$ (cf. \cite[Theorem 9.1]{BertramThaddeus2001} and
\cite[Proposition~2.2]{BokstedtRomao2014}), so its pullback of $\widetilde J_C$ is $\unic$. Rational homology of a finite
quotient agrees with the coinvariants of the homology upstairs, including in the presence of stabilizers;
this follows, for example, by equivariant triangulation and averaging. Since taking coinvariants over $\Q$ is exact, the same holds
for relative homology. Hence
\begin{gather*}
 \Ho{i}(\uniu;\Q) \cong \Ho{i}(V;\Q)_{\mathfrak S_{2g - 2}},\\
 \Ho{i}(\unic,\uniu;\Q) \cong \Ho{i}(M_{\mathbf 1},V;\Q)_{\mathfrak S_{2g - 2}}.
\end{gather*}
The lemma follows from \labelcref{eq:weighted-relative}.
\end{proof}

\begin{corollary}\label{cor:image-infinite}
The image of
\[
\Ho{2g - 2}(\uniu;\Q) \longrightarrow \Ho{2g - 2}(\unic;\Q)
\]
is infinite-dimensional and has finite codimension.
\end{corollary}
\begin{proof}
Apply \cref{lem:BR,lem:relative-finite} to the long exact sequence of $(\unic, \uniu)$.
\end{proof}

To describe the subgroup corresponding to $q_U$, consider the Abel--Jacobi map, cf.~\cite{Salter2025}
\[
 \begin{array}{rcl}
  \overline\lambda\colon C^{(2g - 2)} & \longrightarrow & \Pic^{2g - 2}(C),\\[2pt]
  D & \longmapsto & \cO_C(D),
 \end{array}
\]
with restriction $\lambda = \overline\lambda|_B$ on $B$. The induced \emph{total-homology homomorphism}
\[
 \lambda_*\colon\Br_{2g - 2}(C) = \pi_1(B)
 \longrightarrow \pi_1(\Pic^{2g - 2}(C)) \cong \Ho{1}(C;\Z)
\]
sends a braid to the total homology class traced by its strands. Although the strands may be permuted, their oriented union is a closed
$1$-cycle on $C$. Set
\begin{equation}\label{eq:Kg-definition}
K_g \coloneqq \ker\lambda_*.
\end{equation}
Because $\unic$ is the universal cover of $C^{(2g - 2)}$, the restriction $q_U\colon \uniu \to B$ corresponds precisely to $K_g$. Thus
\begin{equation}\label{eq:Kg-U}
 \begin{gathered}
  \pi_1(\uniu) \cong K_g,\\
  \uniu \simeq K(K_g,1).
 \end{gathered}
\end{equation}
Translating by $K_C^{-1}$ gives the map
\begin{equation}\label{eq:normalized-AJ}
 \begin{array}{rcl}
  a_C\colon C^{(2g - 2)} & \longrightarrow & J_C,\\[2pt]
  D & \longmapsto & \cO_C(D) \otimes K_C^{-1}.
 \end{array}
\end{equation}
The induced homomorphism $\lambda_*$ and the corresponding cover are unchanged. In this normalization, $a_C^{-1}(0)=|K_C|$.

\section{Geometric obstructions to asphericity}\label{sec:geometric}

\subsection{The principal stratum over moduli}
Let $\cT_g$ be Teichm\"uller space, and let $\PP\cE \to \cT_g$ be the projectivized Hodge bundle, with fiber
$\PP \coHo{0}(C, K_C) \cong \PP^{g - 1}$ over a marked curve $C$. Denote by $X \subset \PP\cE$ the locus of differentials whose zero
divisors are reduced. It is a connected Teichm\"uller-marked covering of the principal stratum $\PH_g(1^{2g - 2})$. As in \cref{sec:intro}, write
\begin{equation}\label{eq:Gamma-definition}
\Gamma_g \coloneqq \pi_1^{\mathrm{orb}}\bigl(\PH_g(1^{2g - 2})\bigr).
\end{equation}

Since $\cT_g$ is contractible, choose a smooth trivialization of the universal curve restricting to the identity
over a chosen general fiber $C$. Recording zero divisors defines a continuous map
\[
 \PP\cE \longrightarrow C^{(2g - 2)}
\]
which takes $X$ into $B$. The total space $\PP\cE$ has the homotopy type of $\PP^{g - 1}$ and is simply connected. Consequently the map
lifts to $\unic$, and its restriction gives a map
\begin{equation}\label{eq:X-to-U}
f\colon X \longrightarrow \uniu.
\end{equation}
We choose the lift so that on the fixed fiber $|K_C| \subset \PP\cE$ it is the lift above $0 \in \widetilde J_C$
in the normalization \labelcref{eq:normalized-AJ}.

\begin{lemma}\label{lem:Salter-pi1}
For $g \ge 7$ and a sufficiently general curve $C$, both
\begin{gather*}
 f_*\colon\pi_1(X) \longrightarrow \pi_1(\uniu)\text{ and}\\
 (f|_{|K_C|_{\mathrm{red}}})_*\colon
 \pi_1(|K_C|_{\mathrm{red}}) \longrightarrow \pi_1(\uniu)
\end{gather*}
are isomorphisms.
\end{lemma}
\begin{proof}
Let $i_C\colon |K_C|_{\mathrm{red}} \hookrightarrow B$ be inclusion.
Salter proves that $i_{C,*}$ is injective and
\[
 \im i_{C,*} = \ker\lambda_*
\]
under the stated genus bound \cite[Theorem~A and \S6, especially the argument following (8)]{Salter2025}. The second assertion
follows at once from \labelcref{eq:Kg-U}, since $q_U\circ f|_{|K_C|_{\mathrm{red}}} = i_C$. In particular, $f_*$ is surjective.

For injectivity, Salter's Theorem~A gives an injection
\(
 \Gamma_g
 \longrightarrow \Mod_{g,2g - 2},
\)
where the simple zeros may be permuted. On the subgroup $\pi_1(X) \hookrightarrow \Gamma_g$, this
injection sends a loop to the point-push along the braid traced by its zeros. It therefore factors as
\[
\pi_1(X)\xrightarrow{f_*}\pi_1(\uniu)
 \xrightarrow{(q_U)_*}\pi_1(B) \hookrightarrow \Mod_{g,2g - 2}.
\]
Here $(q_U)_*$ is induced by the covering and the last arrow is the point-pushing map in the Birman exact sequence.
Since the composite is injective, so is $f_*$.
\end{proof}

\begin{theorem}\label{thm:geometric}
For $g \ge 7$, the principal stratum $\PH_g(1^{2g - 2})$ is not an orbifold $K(\pi, 1)$.
\end{theorem}
\begin{proof}
If the principal stratum were an orbifold $K(\pi, 1)$, so would be its Teichm\"uller-marked covering $X$. Since $\uniu$ is aspherical
and $f_*$ is an isomorphism by \cref{lem:Salter-pi1}, Whitehead's theorem would make $f\colon X \to \uniu$ a homotopy equivalence.

The composite
\[
\Ho{2g - 2}(X;\Q) \longrightarrow \Ho{2g - 2}(\uniu;\Q)
\longrightarrow \Ho{2g - 2}(\unic;\Q)
\]
would then have infinite-dimensional image by \cref{cor:image-infinite}. But the map $X \to \unic$ extends over $\PP\cE$, and
\[
 \Ho{2g - 2}(\PP\cE;\Q)
 \cong \Ho{2g - 2}(\PP^{g - 1};\Q) \cong \Q.
\]
Thus the image of $\Ho{2g - 2}(X;\Q) \to \Ho{2g - 2}(\unic;\Q)$ has dimension at most one, a contradiction.
\end{proof}

\begin{remark}\label{rem:geometric-range}
The hypothesis $g \ge 7$ in \cref{thm:geometric} comes from the range of Salter's fundamental-group theorem \cite{Salter2025}.
The homological part of the argument applies in every genus $g \ge 2$; a corresponding improvement of the fundamental-group
identification would extend this geometric proof to genera $3 \le g \le 6$.
\end{remark}

The same argument applies directly to the reduced canonical linear system on one general curve.
\begin{corollary}\label{cor:fixed-principal}
For a sufficiently general curve $C$ of genus $g \ge 7$, the locus $|K_C|_{\mathrm{red}}$ is not a $K(\pi, 1)$.
\end{corollary}
\begin{proof}
By \cref{lem:Salter-pi1}, the map $|K_C|_{\mathrm{red}} \to \uniu$ induces an isomorphism on fundamental groups.
If the source were aspherical, this map would be a homotopy equivalence. The composite with
$\uniu \hookrightarrow \unic$, however, factors through $|K_C| \cong \PP^{g - 1}$. Its image in degree
$2g - 2$ therefore has dimension at most one, contrary to \cref{cor:image-infinite}.
\end{proof}

\subsection{An Euler characteristic obstruction for other signatures}
For a partition $\kappa = (k_1, \ldots, k_m)\vdash 2g - 2$, set
\[
 B_\kappa \coloneqq
 \left\{\sum_{i = 1}^m k_i p_i \in C^{(2g - 2)}
    \ \middle|\ p_i \in C,\ p_i \ne p_j\text{ for }i \ne j\right\}.
\]
Points of the same multiplicity are unordered.
For the principal signature, $B_{(1^{2g - 2})} = B$. The weighted Abel--Jacobi map in Salter's notation is
\[
\begin{array}{rcl}
\lambda_{\kappa}\colon B_\kappa & \longrightarrow & \Pic^{2g - 2}(C),\\[2pt]
D & \longmapsto & \cO_C(D).
\end{array}
\]
Recall that $r = \#\{i:k_i \ge 2\}$ and $d(\kappa) = \sum_{k_i \ge 2}k_i$.

\begin{proposition}\label{prop:fixed-euler}
Let $C$ be a sufficiently general curve of genus $g$ and suppose
\[
g \ge d(\kappa) + \max\{r + 4,7\}.
\]
Then $|K_C|_\kappa$ is not a $K(\pi, 1)$.
\end{proposition}
\begin{proof}
Salter's proof of Theorem~A identifies the inclusion $|K_C|_\kappa \hookrightarrow B_\kappa$ as an injection on fundamental groups
with image $\ker(\lambda_{\kappa,*})$ \cite[\S6]{Salter2025}. The genus bound ensures that $\kappa$ has simple entries;
moving one simple support point around $C$ shows that $\lambda_{\kappa,*}$ is surjective. Let
\[
U_\kappa \longrightarrow B_\kappa
\]
be the connected covering corresponding to this kernel. The ordered configuration space is aspherical by
Fadell--Neuwirth. Permutations of equally weighted points act freely, so the quotient $B_\kappa$ and its cover $U_\kappa$ are aspherical as well.

Suppose $|K_C|_\kappa$ were aspherical.
The natural lift $|K_C|_\kappa \to U_\kappa$ would then be a homotopy equivalence.
Since $|K_C|_\kappa$ is a complex algebraic variety of finite type, it has finite CW homotopy type, and so would $U_\kappa$.

The Jacobian $\Pic^{2g - 2}(C)$ is a $K(\Z^{2g}, 1)$, and $U_\kappa$ models the homotopy fiber of $\lambda_\kappa$. Thus the homotopy fibration
\[
U_\kappa \longrightarrow B_\kappa
 \xrightarrow{\lambda_\kappa}\Pic^{2g - 2}(C)
\]
has base and fiber of finite CW homotopy type. The homology Serre spectral sequence, with its
finite-dimensional local systems, gives the Euler characteristic identity
\[
\chi(B_\kappa)
 =\chi(U_\kappa)\chi(\Pic^{2g - 2}(C)) = 0.
\]
Let $m_j$ be the number of entries equal to $j$ in $\kappa$. The forgetful fibrations give the Euler characteristic of
the ordered configuration space. Dividing by the order of the group permuting equally weighted points gives
\[
\chi(B_\kappa)
=\frac{\prod_{i = 0}^{m - 1}(2 - 2g - i)}{\prod_j m_j!} \ne 0.
\]
This contradiction proves the proposition.
\end{proof}

\section{Infinite group homology and geometric consequences}\label{sec:groups}

\subsection{The family of Abel--Jacobi covers}
By \labelcref{eq:Kg-U}, \cref{lem:relative-finite}, and \cref{cor:image-infinite},
\begin{gather*}
\dim_{\Q}\Ho{i}(K_g;\Q) < \infty\quad(i < 2g - 2),\\
\dim_{\Q}\Ho{2g - 2}(K_g;\Q) = \infty.
\end{gather*}
In particular, the \emph{simple braid group} $K_g$ is not of type $\on{FP}_{2g - 2}(\Q)$: for any group $G$, type $\on{FP}_{2g - 2}(\Q)$
would imply finite-dimensional rational homology through degree $2g - 2$. By Alonso's finiteness
theorem \cite{Alonso1992}, $K_g$ therefore admits no synchronous bounded combing.
We now prove the corresponding finiteness obstruction for the fundamental group of the principal stratum.

Let $\cJ \to \cM_g$ be the relative Jacobian, with its canonical zero section, and let $\tcJ \to \cJ$
be its fiberwise universal cover, realized via the relative tangent space at that section.
The normalized maps \labelcref{eq:normalized-AJ} define a relative Abel--Jacobi map.
Pulling back the fiberwise universal
cover along this map and restricting to reduced divisors gives a pair of locally trivial orbifold families
\[
\cU \subset \cY \longrightarrow \cM_g,
\]
with fibers $\uniu \subset \unic$. For each $C \in \cM_g$, recall that $B = B_{(1^{2g - 2})} \subset C^{(2g - 2)}$ is the locus of reduced divisors. Then
\[
\cU = \left\{(C,D,v): D \in B,\quad
 \exp_C(v) = \cO_C(D) \otimes K_C^{-1}\right\}.
\]
To see local triviality, choose a smooth trivialization of the universal curve over a small chart in $\cM_g$.
The induced identifications of $\Ho{1}(C;\Z)$ identify the covering subgroups over this chart.
Since both $\uniu$ and the orbifold
$\cM_g$ are aspherical, $\cU$ is an orbifold $K(\pi, 1)$.
For $g \ge 2$, the homotopy exact sequence of $\cU \to \cM_g$ gives
\begin{equation}\label{eq:Gamma-extension}
1 \longrightarrow K_g \longrightarrow \pi_1^{\mathrm{orb}}(\cU)
 \longrightarrow \Mod_g \longrightarrow 1.
\end{equation}

The canonical zero lift gives a map over $\cM_g$,
\begin{equation}\label{eq:zero-section-map}
\begin{array}{rcl}
s\colon\PH_g(1^{2g - 2}) & \longrightarrow & \cU,\\[2pt]
(C,[\omega]) & \longmapsto & (C,\Div\omega,0).
\end{array}
\end{equation}

\begin{proposition}\label{prop:group-identification}
If $g \ge 7$, the map \labelcref{eq:zero-section-map} induces an isomorphism
\[
s_*\colon
\Gamma_g = \pi_1^{\mathrm{orb}}\bigl(\PH_g(1^{2g - 2})\bigr)
\xrightarrow{\ \sim \ }\pi_1^{\mathrm{orb}}(\cU).
\]
\end{proposition}
\begin{proof}
Pull back \labelcref{eq:zero-section-map} to $\cT_g$. The source becomes $X$, and the target is a bundle with fiber $\uniu$ over the
contractible space $\cT_g$. By \cref{lem:Salter-pi1}, the map between these pullbacks induces an isomorphism on fundamental groups.
The two covering sequences give the following commutative diagram with exact rows.
\[
\begin{CD}
1 @>>> \pi_1(X)       @>>> \Gamma_g                     @>>> \Mod_g @>>> 1\\
@.     @V{f_*}VV            @V{s_*}VV                    @V{\id}VV @.\\
1 @>>> \pi_1(\uniu)   @>>> \pi_1^{\mathrm{orb}}(\cU)    @>>> \Mod_g @>>> 1 .
\end{CD}
\]
The left vertical map is an isomorphism by \cref{lem:Salter-pi1}. The right vertical map is the identity
because $s$ lies over $\cM_g$. The short five lemma gives the result. The corresponding framed mapping class
group description is given in \cite[Corollary~B]{Salter2025}.
\end{proof}

\subsection{The canonical linear system and coinvariants}
Let
\begin{gather*}
V_C \coloneqq \coHo{0}(C,K_C)^\vee,\\
\Lambda \coloneqq \Ho{1}(C;\Z) \subset V_C,\\
J_C = V_C / \Lambda,
\end{gather*}
where the lattice embeds by integration. The covering $\unic \to C^{(2g - 2)}$ may be described as
\[
\unic = \{(D,v) \in C^{(2g - 2)} \times V_C:[v] = a_C(D)\}.
\]
For each $\alpha \in \Lambda$, the fiber of $\unic \to V_C$ over $\alpha$ is a lift
\[
F_\alpha \cong |K_C| \cong \PP^{g - 1}.
\]
The lifts are pairwise disjoint. We compute their self-intersections from the normal bundle of $|K_C|$
in the symmetric product (cf.\ \cite[Lemma 3.6]{BertramThaddeus2001}).

\begin{lemma}\label{lem:intersection}
For all $\alpha, \beta \in \Lambda$,
\[
[F_\alpha]\cdot[F_\beta] = (-1)^{g - 1}\delta_{\alpha\beta}.
\]
Moreover, the subspace $\bigoplus_{\alpha \in \Lambda}\Q[F_\alpha] \subset \Ho{2g - 2}(\unic;\Q)$ is a $\Mod_g$-equivariant direct summand.
\end{lemma}
\begin{proof}
For one lift $F = F_\alpha$, the universal canonical divisor on $C \times F$ has line bundle $K_C\boxtimes\cO_F(1)$.
Push forward the defining sequence of this divisor and compare it with the Euler sequence for $T_F$. By Serre duality we obtain
\begin{equation}\label{eq:normal-exact}
0 \longrightarrow N_{F / \unic} \longrightarrow
 \coHo{1}(C,\cO_C) \otimes \cO_F
 \longrightarrow \cO_F(1) \longrightarrow 0.
\end{equation}
Thus $N_{F / \unic} \cong \Omega_F^1(1)$ and, with $h = c_1(\cO_F(1))$,
\[
\int_F c_{g - 1}(N_{F / \unic})
=\int_F(-1)^{g - 1}h^{g - 1} = (-1)^{g - 1}.
\]
Distinct lifts are disjoint, proving the intersection formula.

The family $\{F_\alpha\}_{\alpha \in \Lambda}$ is locally finite because the map $\unic \to V_C$ is proper and
$\Lambda$ is discrete. Every ordinary homology class can be represented by a compact cycle, so
\begin{equation}\label{eq:projection-P}
 \begin{array}{rcl}
  P\colon\Ho{2g - 2}(\unic;\Q) & \longrightarrow &
      \displaystyle\bigoplus_{\alpha \in \Lambda}\Q[F_\alpha],\\[2pt]
  \eta & \longmapsto & \displaystyle(-1)^{g - 1}
      \sum_{\alpha \in \Lambda}(\eta\cdot[F_\alpha])[F_\alpha]
 \end{array}
\end{equation}
is a well-defined projection of $\Ho{2g - 2}(\unic;\Q)$ onto their span.

The relative projectivized Hodge bundle, together with the sections of the period lattice, shows that the
monodromy of $\cY \to \cM_g$ permutes $[F_\alpha]$ through the natural action of $\Mod_g$ on $\Lambda$.
It preserves complex orientations and intersection numbers, and hence commutes with \labelcref{eq:projection-P}. Thus $P$ is equivariant.
\end{proof}

\begin{proposition}\label{prop:coinvariants}
The coinvariant space
\[
\Ho{0}\bigl(\Mod_g;\Ho{2g - 2}(K_g;\Q)\bigr)
\]
is infinite-dimensional.
\end{proposition}
\begin{proof}
The classes $[F_\alpha]$ form a basis for the summand in \cref{lem:intersection}. Its coinvariants have a basis
indexed by the $\Mod_g$-orbits in $\Lambda$. Positive multiples of a fixed primitive vector have distinct divisibilities and hence lie in
distinct orbits. Therefore
\[
\dim_{\Q}\Ho{2g - 2}(\unic;\Q)_{\Mod_g} = \infty.
\]
By \cref{cor:image-infinite}, the $\Mod_g$-equivariant map $\Ho{2g - 2}(\uniu;\Q) \to \Ho{2g - 2}(\unic;\Q)$
has finite-dimensional cokernel. Taking coinvariants is right exact, so the induced map on
coinvariants also has finite-dimensional cokernel. Its source, identified with the group in the statement by
\labelcref{eq:Kg-U}, is therefore infinite-dimensional.
\end{proof}

\subsection{Passage to the stratum fundamental group}
	Recall that a group $G$ is of type $\on{FP}_n(\Q)$ if the trivial $\Q G$-module $\Q$ admits a projective resolution
	\[
	\dots \to P_{n} \to P_{n - 1} \to \dots \to P_{0} \to \Q \to 0
	\]
	in which $P_i$ is finitely generated over $\Q G$ for $0 \leq i \leq n$. We say $G$ has type $\on{FP}_\infty(\Q)$ if it has type
$\on{FP}_n(\Q)$ for each $n$.
    If $G$ is of type $\on{FP}_n(\Q)$, then $\Ho{k}(G;\Q)$ is finite-dimensional for $k \le n$. More generally, for any finite-dimensional
rational $G$-module $M$ we have
	\begin{equation}
		\label{eq:finite}
		\dim_{\Q}\Ho{k}(G;M) < \infty \quad \text{for}\ k \le n.
	\end{equation}

\begin{theorem}\label{thm:group-homology}
For $g \ge 2$, the group $\pi_1^{\mathrm{orb}}(\cU)$ satisfies
\[
\dim_{\Q}\Ho{2g - 2}\bigl(\pi_1^{\mathrm{orb}}(\cU);\Q\bigr) = \infty.
\]
For $g \ge 7$, the same conclusion holds for $\Gamma_g$. In particular, $\Gamma_g$ is not of type $\on{FP}_{2g - 2}(\Q)$ in this range.
\end{theorem}
\begin{proof}
Apply the Lyndon--Hochschild--Serre homology spectral sequence to \labelcref{eq:Gamma-extension}:
\[
E^2_{a,b} = \Ho{a}\bigl(\Mod_g;\Ho{b}(K_g;\Q)\bigr)
\Longrightarrow \Ho{a + b}\bigl(\pi_1^{\mathrm{orb}}(\cU);\Q\bigr).
\]
By \cref{prop:coinvariants}, $E^2_{0, 2g - 2}$ is infinite-dimensional.
There are no outgoing differentials from this term.
The only incoming differentials have sources
\[
E^r_{r,2g - 2 - r + 1},\qquad 2 \le r \le 2g - 2 + 1.
\]
By \cref{lem:relative-finite}, the coefficient module $\Ho{2g - 2 - r + 1}(K_g;\Q)$ is finite-dimensional.
Mapping class groups have type $\on{FP}_\infty(\Q)$ \cite{JiWolpert2009}; thus every possible source is
finite-dimensional by \labelcref{eq:finite}. Only finitely many differentials enter $E^r_{0, 2g - 2}$, and its
$E^\infty$ term remains infinite-dimensional. This is a subquotient of $\Ho{2g - 2}\bigl(\pi_1^{\mathrm{orb}}(\cU);\Q\bigr)$,
proving the assertion. For $g \ge 7$, \cref{prop:group-identification} identifies this group homology with $\Ho{2g - 2}(\Gamma_g;\Q)$.
\end{proof}

\begin{remark}
For $g \ge 7$, Salter's results \cite{Salter2025} imply that
$\Gamma_g$ is finitely presented, hence of type $\on{FP}_2(\mathbb Q)$.
It is natural to ask for the largest $m$ such that
$\Gamma_g$ is of type $\on{FP}_m(\mathbb Q)$.
  Currently, $2 \le m < 2g - 2$.
\end{remark}

\subsection{Consequences for the asymptotic geometry of the group}
 Recall that mapping class groups of finite-type surfaces have type $\on{FP}_\infty(\Z)$ \cite{Harer1986, JiWolpert2009}, hence have
type $\on{FP}_\infty(\Q)$. Since type $\on{FP}_m(\Q)$ is invariant under passage to finite-index subgroups and
finite extensions \cite{Brown1982}, \cref{thm:group-homology} gives the following corollary.

\begin{corollary}\label{cor:not-commensurable}
For $g \ge 7$, the orbifold fundamental group of $\PH_g(1^{2g - 2})$ is not commensurable with any mapping class group of a finite-type surface.
\end{corollary}

For comparison, Randal-Williams \cite{RW14} established homological stability for framed mapping class groups of surfaces with
boundary, including the vanishing of their positive-degree stable rational homology. Our infinite-dimensional group homology occurs in degree
$2g - 2$, well beyond the stable range, and concerns the framing stabilizers arising from strata of differentials.

The idea of contractibility also has a natural coarse geometric
counterpart through
\emph{combings}. A contraction may be viewed as a family of paths from
a basepoint to every point, varying continuously with the endpoint.
A combing replaces this continuity with uniform
Lipschitz control in a discrete setting. A finitely generated group $G$ is \emph{combable} if in a
Cayley graph $\Gamma$ of $G$, one can choose a finite edge
path from the identity to each vertex of $\Gamma$
so that paths to adjacent vertices remain a uniformly bounded
distance apart when traversed at unit speed:

\begin{definition}
	\label{def:combing}
	Let $G$ be a finitely generated group, let $S$ be a finite symmetric
	generating set, and equip the Cayley graph
	$\Gamma=\operatorname{Cay}(G,S)$ with the path metric $d_\Gamma$ in which
	each edge has length one.
	A \emph{synchronous combing} of $G$ is a choice, for every $g \in G$, of
	a finite edge path
	\[
	\gamma_g\colon [0,\ell_g] \longrightarrow \Gamma
	\]
	from the identity vertex to $g$, parametrized by arclength, satisfying
	the following \emph{fellow-traveller property}.
	Extend each path by setting $\gamma_g(t) = g$ for $t \geq \ell_g$.
	There is a constant $K \geq 0$ such that
	\[
	d_\Gamma\bigl(\gamma_g(t),\gamma_h(t)\bigr) \leq K
	\qquad\text{for all }t \geq 0
	\]
	whenever $g$ and $h$ are adjacent in $\Gamma$.
	The group $G$ is \emph{combable} if it admits such a combing for some
	finite symmetric generating set.
\end{definition}

By Alonso's theorem \cite{Alonso1992}, every finitely generated group with a synchronous bounded combing has type $\on{FP}_\infty(\Z)$.
\Cref{thm:group-homology} therefore gives the following corollary.

\begin{corollary}\label{cor:noncombable}
For $g \ge 7$, the group $\Gamma_g$ is not combable. In particular, it is neither automatic nor semihyperbolic.
\end{corollary}

The notion in \cref{def:combing} is also called synchronously combable. A much weaker notion is asynchronously combable.
However, $\Gamma_g$ as in \cref{cor:noncombable} is also not asynchronously combable; see \cref{thm:group-homology} and
 \cite[Theorem 1]{ji2013bounded}.

An \emph{asymptotic cone} of a group is, roughly speaking, a metric space obtained by rescaling its Cayley
graph by a sequence of factors tending to zero (thus viewing the group from increasingly far away) and taking a limit in an
appropriate sense. See \cite[Chapter I.5]{Bridsonhaefliger} for a detailed introduction.
For example, an asymptotic cone of $\Z^2$ is a copy of $\R^2$ (as we can view $\Z^2$ as a gradually denser grid in $\R^2$), equipped
with an appropriate norm. Asymptotic cones are key objects for understanding large-scale geometry of a group.

The obstruction also has consequences for asymptotic cones. By \cite{Riley2003}, if all asymptotic
cones of a finitely generated group are $N$-connected, the group is of type $F_{N + 1}$. So \cref{thm:group-homology} implies
that $\Gamma_g$ has at least one asymptotic cone that is not $(2g - 3)$-connected, hence not weakly contractible.
On the other hand, if a finitely generated group has a coarse median structure, then all of its asymptotic
cones are weakly contractible by \cite[Proposition~9.1]{Bowditch2013} and \cite[Proposition~12.4.7]{BowditchMedian}. Hence we obtain:

\begin{corollary}\label{cor:cones}
For $g \ge 7$, at least one asymptotic cone of $\Gamma_g$ is not contractible.
Consequently, $\Gamma_g$ has no finite-rank coarse median structure;
in particular, it is not quasi-isometric to a finite-rank coarse median group, including an ordinary mapping class group.
\end{corollary}

These conclusions concern the large-scale geometry of the fundamental group.
They are separate from the direct geometric
non-asphericity of \cref{thm:geometric}, which is a statement about the higher homotopy of the stratum itself.

\part{Canonical covers of \texorpdfstring{$k$}{k}-differentials and Smith theory}
\label{part:2}

\section{Covers and fixed loci}\label{sec:fixed}

\subsection{Canonical covers and Teichm\"uller markings}
Let $k \ge 2$ and let $\mu = (w_1, \ldots, w_s)$ be a tuple of integers such that $\sum_{i = 1}^s w_i = k(2h - 2)$.
As in \cite{BCGGM19}, $\Omega^k\cM_h(\mu)$ parametrizes tuples $(C, \xi, z_1, \ldots, z_s)$ with $\ord_{z_i}\xi = w_i$; the points are labeled
even when their orders coincide. Here $w_i = 0$ means an \emph{ordinary marked point}.
Its projectivization is denoted by $\POm^k\cM_h(\mu)$. We write $\PH_g(\kappa)$ and $\PQ_h(\mu)$ in the Abelian and
quadratic cases, respectively. When the locus of a given signature is disconnected, the term ``stratum'' refers to a connected
component, as in \cref{sec:intro}.

A $k$-differential $\xi$ is \emph{primitive} if it is not a nontrivial power of a differential of smaller order.
By \cite[Proposition~2.4]{BCGGM19}, primitivity is equivalent to connectedness of the \emph{canonical cyclic cover}
\begin{equation}\label{eq:canonical}
 \begin{gathered}
  \pi\colon\widehat C \longrightarrow C, \\
  \pi^*\xi = \omega^k,
 \end{gathered}
\end{equation}
where $\omega$ is an Abelian differential on $\widehat C$ satisfying  $\sigma^*\omega = \zeta\omega$,
with $\zeta$ a chosen primitive $k$th root of unity and $\sigma$ the corresponding holomorphic deck generator of $\pi$. Thus
\[
\operatorname{Deck}(\pi) = \langle\sigma\rangle \cong \Z / k\Z.
\]
The condition $\gcd(k, w_1, \ldots, w_s) = 1$ guarantees primitivity, although it is not necessary.

For a marked point of order $w_i$, set
\begin{equation}\label{eq:orders}
 \begin{gathered}
  d_i \coloneqq \gcd(k,w_i), \\
  e_i \coloneqq k / d_i, \\
  \nu_i \coloneqq (k + w_i) / d_i - 1.
 \end{gathered}
\end{equation}
Above $z_i$ there are $d_i$ points. At each of them $\pi$ has local degree $e_i$ and $\omega$ has order $\nu_i$. Thus the genus $g$ and
signature $\kappa$ of $\omega$ are
\begin{equation}\label{eq:genus}
 \begin{gathered}
  g = 1 + k(h - 1) + \frac12\sum_{i = 1}^s(k - d_i), \\
  \kappa = (\nu_1^{d_1},\ldots,\nu_s^{d_s}).
 \end{gathered}
\end{equation}
For these formulas, see \cite[\S2.1, Proposition~2.4]{BCGGM19}. The signature $\kappa$ records every point above a marked point of $C$.
In the covering construction we retain points of order zero. We discard the corresponding entries when we forget these markings.

Fix a closed oriented surface $S$ of genus $h$ with an ordered set $\Sigma$ of $s$ marked points, weighted by $\mu$,
and write $\surfk$ for this weighted surface. The \emph{Teichm\"uller-marked stratum} is
\begin{equation}\label{eq:framed}
 \PTOm^k(\surfk) \coloneqq
 \POm^k\cM_h(\mu) \times_{\cM_{h,s}}\cT(S,\Sigma).
\end{equation}
This marking convention is in the same spirit as those studied in \cite{KQ20, BMQS24}, except that the poles are not real-blown-up.
A Teichm\"uller marking is an orientation-preserving homeomorphism $f\colon S \to C$ taking the ordered points of $\Sigma$
to the corresponding marked points of $C$. We take markings up to isotopy relative to the marked points and
biholomorphism of the target curve. Thus a point of \labelcref{eq:framed} consists of a projective $k$-differential
together with a marking of its underlying curve.

Choose a connected component
\[
 \connC \subset \PTOm^k(\surfk)
\]
consisting of primitive $k$-differentials. For $(C,[\xi],f) \in \connC$, analytic continuation of a local
$k$th root of $\xi$, transported through $f$, gives a character
\[
 \rho_{\xi,f}\colon\pi_1(S\setminus\Sigma) \longrightarrow \mu_k,
\]
where $\mu_k$ is the group of $k$th roots of unity. The character is independent of the choice of representative of $[\xi]$.
In a local trivialization of the family of punctured surfaces its values vary continuously in the finite
group $\mu_k$, so the character is constant on the connected component $\connC$. Fix the connected topological cyclic branched cover
\[
 \pi_0\colon\widehat S \longrightarrow S
\]
obtained by completing the unbranched cover of $S\setminus\Sigma$ associated with this common character.
Choose its deck generator $\tau$ compatibly with $\sigma$ in \labelcref{eq:canonical}, and define
\[
 G \coloneqq \langle\tau\rangle \cong \Z / k\Z.
\]
Since $\ker\rho_{\xi, f}$ is normal, $\pi_0$ is a regular cyclic branched cover with quotient $\widehat S / G = S$.

For each $(C,[\xi],f) \in \connC$, let $\pi\colon\widehat C \to C$ be its canonical cover.
Equality of the monodromy characters gives a homeomorphism $\widehat f\colon\widehat S \to \widehat C$ such that
\begin{equation}\label{eq:compatible-marking}
 \begin{cases}
  \pi\circ\widehat f = f\circ\pi_0,\\
  \sigma\circ\widehat f = \widehat f\circ\tau.
 \end{cases}
\end{equation}
The classification of unbranched covers gives $\widehat f$ away from the marked points, and the matching branching data extend
it over their preimages. We call $\widehat f$ a \emph{compatible marking}. It is unique up to a deck transformation of $\pi$.
The marking $f$ specifies the monodromy character on the reference surface $S$.

We use the \emph{totally marked} convention
\begin{equation}\label{eq:marked-equality}
 \widehat\Sigma \coloneqq \pi_0^{-1}(\Sigma).
\end{equation}
In particular, we mark every point above a downstairs marked point, including ramification points at which $\omega$ is regular.
This set contains all zeros and poles of $\omega$. Order the points of $\widehat\Sigma$ by fibers of $\pi_0$ and assign
the orders in \labelcref{eq:orders}. The ordering is auxiliary: deck transformations may permute points within a fiber, but they
preserve their orders. After studying the fixed locus we forget the points of order zero; see \cref{lem:forget-marks}.

\subsection{The fixed component}
Assume $g \ge 2$ and $3h - 3 + s > 0$, as in our applications.

Under the usual left action of the mapping class group on $\cT(\widehat S, \widehat\Sigma)$, the deck generator $\tau$ sends a marking
$\widehat f$ to $\widehat f\circ\tau^{-1}$. The same rule defines an action on the Teichm\"uller-marked projective Abelian stratum,
\[
 \begin{array}{rcl}
 [\widehat C,[\omega],\widehat f] & \longmapsto &
 [\widehat C,[\omega],\widehat f\circ\tau^{-1}].
 \end{array}
\]
It preserves the signature, since $\tau$ permutes points in each fiber of $\pi_0$ with the same orders.
For a canonical cover, compatibility of the markings gives
\begin{equation}\label{eq:action-marking}
 \widehat f\circ\tau^{-1} = \sigma^{-1}\circ\widehat f.
\end{equation}
The holomorphic deck transformation $\sigma^{-1}$ therefore realizes the change of marking. It preserves $[\omega]$ since
$\sigma^*\omega = \zeta\omega$. Hence the marked canonical cover is fixed by $G$. Here $G$ acts on the marking.
At a fixed point, a holomorphic automorphism realizes this action.

Pulling back complex structures under $\pi_0$ defines a holomorphic covering construction
\begin{equation}\label{eq:Phi}
 \Phi\colon\cT(S,\Sigma) \longrightarrow \cT(\widehat S,\widehat\Sigma).
\end{equation}
Our marking convention $\widehat\Sigma = \pi_0^{-1}(\Sigma)$ makes this the totally marked construction of
\cite[Definition~6.1]{Servan26}; in particular, $\Phi$ is an embedding. Since $\pi_0$ is regular, Serv\'an's fixed-locus
theorem \cite[\S6.2, Lemma~6.6]{Servan26} gives
\begin{equation}\label{eq:Teich-fixed}
 \Phi(\cT(S,\Sigma)) = \cT(\widehat S,\widehat\Sigma)^G.
\end{equation}
To pass from the fixed marked curves in \labelcref{eq:Teich-fixed} to fixed projective differentials, we also need the
\emph{eigencharacter} of the deck group on the line spanned by the differential.

\begin{proposition}\label{prop:fixed-component}
Let $\connC$ be a connected component of \labelcref{eq:framed} consisting of primitive $k$-differentials, and
suppose its canonical covers have genus $g \ge 2$. Let $X$ be the connected component of the
Teichm\"uller-marked projectivized Abelian stratum with all points of $\widehat\Sigma$ marked, including those
of order zero, that contains the canonical covers of points of $\connC$. Then the topological deck
group $G \cong \Z / k\Z$ acts holomorphically on $X$, and the canonical cover map
\[
 \Psi\colon\connC \longrightarrow X
\]
identifies $\connC$ with a connected component of $X^G$.
\end{proposition}

\begin{proof}
The canonical cover gives a well-defined continuous map $\Psi\colon\connC \to X$: two compatible markings
differ by a deck transformation, which is holomorphic and preserves the projective differential.
By \labelcref{eq:action-marking}, every point in $\Psi(\connC)$ is fixed by $G$. Hence $G$ preserves $X$.

Let $F$ be the connected component of $X^G$ containing $\Psi(\connC)$. By \labelcref{eq:Teich-fixed}, any $[\widehat C,[\omega],\widehat f] \in F$
is a marked cyclic cover $\pi\colon\widehat C \to C$ of the fixed topological type, with holomorphic deck generator
$\sigma$ corresponding to $\tau$. Since $[\omega]$ is fixed, we have
\[
 \sigma^*\omega = \lambda\omega,\qquad \lambda \in \mu_k.
\]
The eigenvalue varies continuously in the finite group $\mu_k$, so it is constant on $F$. Its value on $\Psi(\connC)$ is $\zeta$. Thus on $F$ we have
\begin{equation}\label{eq:faithful}
 \sigma^*\omega = \zeta\omega.
\end{equation}
It follows that $\omega^k$ descends to a $k$-differential $\xi$ on $C$.

To compute the signature of $\xi$, we include the ramification points at which $\omega$ is regular.
If $y \in \widehat C$ has stabilizer of order $e\mid k$ and $r = \ord_y(\omega)$, then in local coordinates the quotient is $z = t^e$.
From $\pi^*\xi = \omega^k$ we obtain
\begin{equation}\label{eq:descend-order}
 \ord_{\pi(y)}(\xi) = \frac{k(r + 1)}e - k.
\end{equation}
The restriction of the eigencharacter $\zeta$ to this stabilizer has order $e$. Comparing its action
on $\omega$ with the local action on $t$ gives $\gcd(e, r + 1) = 1$, and hence
\[
 \gcd\bigl(k,\ord_{\pi(y)}\xi\bigr) = k / e.
\]
In particular, a ramification point with $r = 0$ descends to a pole of order $k - k / e$. Such points have been retained in $\widehat\Sigma$.
The fixed ramification data and the marked orders upstairs therefore recover the prescribed signature $\mu$ downstairs.
Away from $\widehat\Sigma$, the cover is unramified and both differentials are regular.
Since $\zeta$ is primitive,
$\pi$ is the connected canonical cover of $\xi$, and $\xi$ is primitive \cite[Proposition~2.4]{BCGGM19}.

By \labelcref{eq:Teich-fixed}, the marked quotient curve varies continuously on $F$. Locally on $F$, choose a representative $\omega$
and descend its invariant $k$th power. A different representative gives the same projective differential downstairs. We obtain a continuous map
\[
 \iota\colon F \longrightarrow \PTOm^k(\surfk).
\]
The injectivity of $\Phi$ determines the marked quotient curve uniquely, and $\pi^*\xi = \omega^k$ determines
$[\xi]$ on this curve. By construction $\iota\circ\Psi = \id_{\connC}$. Since $F$ is connected, $\iota(F)$ lies in $\connC$.
Conversely, taking the canonical cover of $\iota(x)$ recovers $x \in F$, so $\Psi\circ \iota = \id_F$.
Thus $\Psi$ identifies $\connC$ with the component $F$ of $X^G$.
\end{proof}

\begin{lemma}\label{lem:forget-marks}
Let $g \ge 2$ and let $\kappa$ be a signature for differentials of any fixed positive order,
allowing entries equal to zero. Write $\kappa^{\times}$ for the signature obtained by deleting the zero entries.
On each connected component of the Teichm\"uller-marked projectivized stratum, forgetting the zero-order marked points is
a homotopy equivalence onto the corresponding component with signature $\kappa^{\times}$.
Consequently the universal covers of these two marked components are homotopy equivalent, and have the same reduced homology and higher homotopy groups.
\end{lemma}
\begin{proof}
The stratum with ordinary marked points is the pullback of the corresponding stratum without them along
the forgetful map between Teichm\"uller spaces. Forgetting one point gives a Bers fibration whose fiber is the universal cover of the
punctured Riemann surface \cite{Bers1973}. This fiber is contractible, since $g \ge 2$. Forgetting the zero-order markings
one at a time therefore gives a sequence of fibrations with contractible fibers, and hence a homotopy equivalence. It induces an
isomorphism on fundamental groups, so the universal covers are homotopy equivalent as well.
\end{proof}

\begin{remark}\label{rem:other-fixed}
The fixed locus can have components with different eigencharacters $\sigma^*\omega = \lambda\omega$. Even after fixing
$\lambda = \zeta$, there may be more than one component; \cref{prop:fixed-component} identifies the one containing
$\Psi(\connC)$. Multiplying $\omega$ by a $k$th root of unity does not change its eigencharacter.
\end{remark}

\section{Covers of genus-one strata}\label{sec:elliptic}

We show that, under the numerical assumptions below, every connected cover of the relevant Teichm\"uller-marked genus-one stratum
has nonzero reduced $\Fp$-homology for every prime $p$. This strengthens the genus-one results of \cite{CHQY26} and provides
the fixed locus needed for Smith theory in \cref{sec:smith}. Let
\[
\mu = (m_1,\ldots,m_s;-n_1,\ldots,-n_t)
\]
be a genus-one signature, where $m_i, n_j > 0$ and $\sum m_i = \sum n_j$. We allow any $k \ge 1$.

\subsection{An arrangement and its periodic complement}
Assume
\begin{equation}\label{eq:gcd-condition}
 \begin{gathered}
  \gcd(m_1,\ldots,m_s,n_1,\ldots,n_t) = 1, \\
  \max\{s,t\} \ge 4.
 \end{gathered}
\end{equation}
Choose a zero as origin if $t \ge 4$, and a pole as origin otherwise.
Let $N = s + t - 1$, and let $\av = (w_1, \ldots, w_N)$ be
the signed orders at the remaining points. Since the sum of all orders is zero, $\gcd(w_1, \ldots, w_N) = 1$.

Fix the pointed elliptic curve $E = \C / \Lambda$. Write $E^*=E\setminus\{0\}$ and $\C^*=\C\setminus\{0\}$, and set
\begin{gather*}
 \on{PB}_{E^*} \coloneqq \PConf_N(E^*), \\
 \begin{array}{rcl}
 \Phi_{\av}\colon E^N & \longrightarrow & E,\\[2pt]
 u & \longmapsto & \displaystyle\sum_i w_i u_i.
 \end{array}
\end{gather*}
By Abel's theorem, the degree-zero divisor
\[
 D_u \coloneqq \sum_i w_i[u_i] - \Bigl(\sum_iw_i\Bigr)[0]
\]
is principal precisely when $\Phi_{\av}(u) = 0$. Thus the locus of principal divisors of the prescribed type on $E$ is
\[
 A_E \coloneqq \Phi_{\av}^{-1}(0) \cap \on{PB}_{E^*}.
\]
Since $\av$ is primitive, $\ker\Phi_{\av} \cong E^{N - 1}$. Under \labelcref{eq:gcd-condition} the
collision loci are proper divisors of this torus, so $A_E$ is nonempty and connected. Since $K_E$ is trivial, a projectivized
$k$-differential of this type is uniquely determined by its divisor, for every $k \ge 1$. Thus $A_E$ is the fiber over
the fixed pointed curve $(E, 0)$ of the forgetful map
\[
 \POm^k\cM_1(\mu) \longrightarrow \cM_{1,1},
\]
where the distinguished zero or pole serves as the marked origin.

Let $\cA_N$ be the arrangement in $\C^N$ consisting of the coordinate hyperplanes $u_i = 0$ and the diagonals $u_i = u_j$ for $i \ne j$. Set
\begin{gather*}
 \on{PB}_{\C^*} \coloneqq \PConf_N(\C^*), \\
 H_{\av}^{\C} \coloneqq \left\{u \in \C^N:\sum_iw_i u_i = 0\right\}.
\end{gather*}
Define the corresponding arrangement complement by
\begin{equation}\label{eq:L-def}
 \begin{gathered}
  L_{\av} \coloneqq H_{\av}^{\C} \cap \on{PB}_{\C^*}, \\
  \widetilde{L}_{\av} \longrightarrow L_{\av}\quad\text{(universal cover).}
 \end{gathered}
\end{equation}
By \cite[Lemmas~3.2 and~4.1]{CHQY26}, the inclusion $L_{\av} \hookrightarrow \on{PB}_{\C^*}$ induces
an isomorphism of fundamental groups under \labelcref{eq:gcd-condition}. We use the following consequence
of the argument in \cite[Proposition~3.3]{CHQY26}.

\begin{lemma}\label{lem:local-acyclic}
For every prime $p$, the universal cover $\widetilde{L}_{\av}$ has nonzero reduced $\Fp$-homology.
\end{lemma}
\begin{proof}
The group $\pi_1(\on{PB}_{\C^*})$ contains $\Z^N$, whereas $L_{\av}$ has the homotopy type of a CW
complex of dimension at most $N - 1$, as in \cite[Proposition~3.3]{CHQY26}.
If $\widetilde{L}_{\av}$ were $\Fp$-acyclic, its cellular chains would give a free resolution of $\Fp$ over
$\Fp[\pi_1(L_{\av})]$ of length at most $N - 1$. This would imply $\cd_{\Fp}(\pi_1(L_{\av})) \le N - 1$, contrary to
\[
 N = \cd_{\Fp}(\Z^N) \le
 \cd_{\Fp}(\pi_1(L_{\av}))=
 \cd_{\Fp}(\pi_1(\on{PB}_{\C^*})).
\]
\end{proof}

Let
\begin{gather*}
 \on{PB}_{\Lambda} \coloneqq \{u \in \C^N:u_i \notin \Lambda,\ u_i - u_j \notin \Lambda\ (i \ne j)\}, \\
 L_{\Lambda,\av} \coloneqq H_{\av}^{\C} \cap \on{PB}_{\Lambda}.
\end{gather*}
The space $L_{\Lambda, \av}$ is connected: it is the complement of a locally finite union of complex affine hyperplanes in $H_{\av}^{\C}$.
The following \emph{radial contraction} gives a homotopy right inverse to the inclusion $L_{\Lambda, \av} \hookrightarrow L_{\av}$.

\begin{lemma}\label{lem:radial}
The inclusion $r\colon L_{\Lambda, \av} \hookrightarrow L_{\av}$ admits a homotopy right inverse $s\colon L_{\av} \to L_{\Lambda, \av}$,
so $r\circ s \simeq \id_{L_{\av}}$.
\end{lemma}
\begin{proof}
Let $\delta > 0$ be the shortest length of a nonzero lattice vector, and choose $0 < \varepsilon < \delta / 2$. Using the Euclidean norm on $\C^N$, define
\[
 \begin{array}{rcl}
  s\colon L_{\av} & \longrightarrow & L_{\Lambda,\av},\\[2pt]
  u & \longmapsto & \displaystyle\frac{\varepsilon}{1 + \|u\|}\,u.
 \end{array}
\]
Each coordinate of $s(u)$ and each pairwise difference is nonzero because $u \in L_{\av}$, and has absolute
value less than $2\varepsilon < \delta$. Thus $s(u) \in L_{\Lambda, \av}$. Interpolating linearly between
$\varepsilon / (1 + \|u\|)$ and $1$ gives a homotopy in $L_{\av}$ from $r\circ s$ to $\id_{L_{\av}}$.
\end{proof}

\subsection{A cover-stable homotopy retract}
To apply \cref{lem:local-acyclic}, we show that $\widetilde{L}_{\av}$ is a \emph{homotopy retract} of every connected
cover of the marked genus-one stratum. We first give the lifting argument that we will apply to the radial contraction.

\begin{lemma}\label{lem:lifting}
Let $L$ and $M$ be connected, locally path-connected spaces admitting universal covers, and suppose
$s\colon L \to M$ and $r\colon M \to L$ satisfy $rs \simeq \id_L$. Let $q_T\colon T \to M$ be a connected covering for which
$(r q_T)_*\colon \pi_1(T) \to \pi_1(L)$ is trivial. Then the universal cover $\widetilde L$ is a homotopy retract of $T$.
Moreover, if $\widetilde L$ is a homotopy retract of $T$, it is a homotopy retract of every connected cover of $T$.
\end{lemma}
\begin{proof}
Write $\nu\colon\widetilde L \to L$ for the universal cover.
The map $r q_T$ lifts to $b\colon T \to \widetilde L$.
Because $\widetilde L$ is simply connected, $s\nu$ lifts through $q_T$ to $a\colon\widetilde L \to T$. Now $\nu ba = rs\nu \simeq \nu$.
Lifting this homotopy to $\widetilde L$ shows that $ba$ is homotopic to a deck transformation of $\nu$. Replacing $b$ by its composition
with the inverse deck transformation gives $ba \simeq \id_{\widetilde L}$. For a connected covering $T' \to T$, the
map $a$ lifts to $T'$ since $\widetilde L$ is simply connected, while the map $b$ composes with the
covering projection. The same retraction identity holds.
\end{proof}

\begin{proposition}\label{prop:cover-stable}
Assume \labelcref{eq:gcd-condition}. Let $\connC$ be any connected component of the Teichm\"uller-marked
projectivized stratum of genus-one $k$-differentials $\PTOm^k(\surfk)$. For every prime $p$, every connected covering space
${\connC}' \to \connC$ has nonzero reduced homology with coefficients in $\Fp$. More precisely, each such cover
has the universal cover $\widetilde{L}_{\av}$ of the arrangement complement $L_{\av}$ in \labelcref{eq:L-def} as a homotopy retract.
\end{proposition}
\begin{proof}
Let $\widetilde{\on{PB}}_{E^*} \to \on{PB}_{E^*}$ be the universal covering. By the Birman exact
sequence, the fiber of the forgetful map $\cT_{1, N + 1} \to \cT_{1, 1}$ over the marked elliptic curve $(E, 0)$ is $\widetilde{\on{PB}}_{E^*}$.
These fibers can be identified over $\cT_{1, 1} \cong \mathbb H$: writing $E_\tau = \C / (\Z + \tau\Z)$
and $u_i = x_i + \tau y_i$ with $x_i, y_i \in \R / \Z$, both the collision conditions and the
Abel--Jacobi condition $\Phi_{\av}(u) = 0$ are independent of $\tau$. Indeed, the latter becomes
\[
 \begin{cases}
  \displaystyle\sum_i w_i x_i \equiv 0\pmod{\Z},\\[2pt]
  \displaystyle\sum_i w_i y_i \equiv 0\pmod{\Z}.
 \end{cases}
\]
Since a projective genus-one $k$-differential is determined by its divisor, this identifies $\connC$, noncanonically, with
\begin{equation}\label{eq:HtimesU}
 \mathbb H \times T,
 \qquad T\text{ a connected component of }
 A_E \times_{\on{PB}_{E^*}}\widetilde{\on{PB}}_{E^*}.
\end{equation}

The covering $\C^N \to E^N$ restricts to $\on{PB}_{\Lambda} \to \on{PB}_{E^*}$. The inverse image of $A_E$ in
$\on{PB}_{\Lambda}$ is the union of the disjoint layers $\sum_iw_i u_i = \lambda$ for $\lambda \in \Lambda$, each a lattice
translate of $L_{\Lambda, \av}$. Choose a lift $\ell\colon\widetilde{\on{PB}}_{E^*} \to \on{PB}_{\Lambda}$ of the universal
covering map $\widetilde{\on{PB}}_{E^*} \to \on{PB}_{E^*}$. On the connected space $T$, the function $\sum_iw_i\ell_i$
takes a constant value $\lambda \in \Lambda$. Since $\av$ is primitive, there exists $v = (v_i) \in \Lambda^N$
with $\sum_iw_iv_i = \lambda$. Replacing $\ell$ by $\ell - v$ makes its restriction to $T$ take values in $L_{\Lambda, \av}$.
Since $T$ is a connected component of the inverse image of this connected space under a covering map, the restriction gives a connected covering
\[
 q_T\colon T \longrightarrow L_{\Lambda,\av}.
\]

Let $i\colon L_{\av} \hookrightarrow \on{PB}_{\C^*}$ and $r\colon L_{\Lambda, \av} \hookrightarrow L_{\av}$
be the natural inclusions. With this choice of $q_T$, the composite
\[
 T\xrightarrow{q_T}L_{\Lambda,\av} \hookrightarrow \on{PB}_{\Lambda} \hookrightarrow \on{PB}_{\C^*}
\]
is the restriction of $\widetilde{\on{PB}}_{E^*}\xrightarrow{\ell - v}\on{PB}_{\Lambda} \hookrightarrow \on{PB}_{\C^*}$, so it induces
the zero map on fundamental groups. Since $i_*\colon\pi_1(L_{\av}) \to \pi_1(\on{PB}_{\C^*})$ is injective by \cite[Lemmas~3.2
and~4.1]{CHQY26}, it follows that $(r q_T)_*=0$.

\Cref{lem:radial,lem:lifting} give a homotopy retract $\widetilde{L}_{\av} \to T \to \widetilde{L}_{\av}$. Since $\mathbb H$ is contractible, \labelcref{eq:HtimesU} gives $\connC \simeq T$. Thus $\widetilde{L}_{\av}$ is a homotopy retract of $\connC$ and, by \cref{lem:lifting}, of every connected cover of $\connC$. The homology assertion follows from \cref{lem:local-acyclic}.
\end{proof}

\section{Smith theory}\label{sec:smith}

\subsection{A fixed-locus criterion}
We use the following form of \emph{Smith theory}: if a finite $p$-group acts smoothly on a
finite-dimensional $\Fp$-acyclic manifold, then its fixed locus is $\Fp$-acyclic, hence nonempty and connected.
For a cyclic group of order $p^a$, this follows by iterating the order-$p$ case \cite[Theorem~4.5]{BV11}.

\begin{theorem}\label{thm:transfer}
Let $k = p^a$ be a prime power and let $\connC$ be a connected component of a Teichm\"uller-marked
projectivized stratum of primitive $k$-differentials. Assume that its canonical covers have genus $g \ge 2$ and that
the marked quotient has positive Teichm\"uller dimension. Let $H$ be the unprojectivized Abelian component
containing the canonical covers, and let $\PP H$ be its projectivization. If every connected cover of
$\connC$ has nonzero reduced $\Fp$-homology, then the orbifold universal cover of $\PP H$ has nonzero reduced $\Fp$-homology.
\end{theorem}
\begin{proof}
Let $X$ be the component of the Teichm\"uller-marked projectivized Abelian stratum containing the
canonical covers of $\connC$. Here we mark all preimages of the downstairs marked points, including
those where the differential is regular. By \cref{prop:fixed-component}, the deck group
$G \cong \Z / p^a\Z$ acts on $X$, and $\connC$ is homeomorphic to a component $F$ of $X^G$.

Let $\nu\colon\widetilde X \to X$ be the universal covering map. Suppose that $\widetilde X$ is $\Fp$-acyclic.
Choose $x \in F$ and $\widetilde x \in \nu^{-1}(x)$. For each $g \in G$ there is a unique lift $\widetilde g$ of the homeomorphism
$g\colon X \to X$ that fixes $\widetilde x$. Uniqueness gives $\widetilde g\widetilde h = \widetilde{gh}$, so
these lifts define a $G$-action on $\widetilde X$. Since $\widetilde X$ is a finite-dimensional smooth manifold, Smith theory implies that
$\widetilde X^G$ is nonempty, connected, and $\Fp$-acyclic.

Let $\widetilde F$ be the component of $\nu^{-1}(F)$ containing $\widetilde x$. Let $\alpha$ be a path in $F$ starting
at $x$, and let $\widetilde\alpha$ be its lift starting at $\widetilde x$. For each $g \in G$, the path
$\widetilde g\circ\widetilde\alpha$ is a lift of $\alpha$ with the same starting point, so it equals $\widetilde\alpha$.
Thus $\widetilde F \subseteq \widetilde X^G$. Conversely, the connected submanifold $\widetilde X^G$ is path-connected.
A path in $\widetilde X^G$ starting at $\widetilde x$ projects into the component $F$ of $X^G$, giving $\widetilde X^G \subseteq \widetilde F$.
Consequently,
\begin{gather*}
 \widetilde X^G = \widetilde F,\\
 \nu|_{\widetilde X^G}\colon\widetilde X^G \longrightarrow F \cong \connC
\end{gather*}
is a connected covering map, since $\widetilde F$ is a component of $\nu^{-1}(F)$. Its domain is $\Fp$-acyclic, contrary to the hypothesis
on the connected covers of $\connC$.

Finally, let $X_0$ be the component obtained from $X$ by forgetting its zero-order markings. By \cref{lem:forget-marks},
the map $X \to X_0$ is a homotopy equivalence, so their universal covers have the same homotopy type. Since $X_0 \to \PP H$ is a
connected orbifold covering, $\widetilde X$ has the homotopy type of the orbifold universal cover of $\PP H$.
\end{proof}

We also obtain a consequence for higher homotopy groups. By \cite[Theorem~1]{MN84}, a simply connected space
with nonzero reduced mod-$p$ homology and vanishing mod-$p$ homology in sufficiently large degrees
has a subgroup $\Z / p\Z$ in infinitely many of its homotopy groups. The universal cover of the stratum is finite-dimensional,
so its homology vanishes in sufficiently large degrees.

\begin{corollary}\label{cor:homotopy}
Under the hypotheses of \cref{thm:transfer}, the orbifold higher homotopy groups of $\PP H$ contain $\Z / p\Z$ in infinitely many degrees.
\end{corollary}

\begin{remark}[Intermediate canonical covers]\label{rem:intermediate-cover}
The same argument applies to strata of higher-order differentials.
Suppose $k = \ell d$, where $d = p^a > 1$, and let $\connC$
be a Teichm\"uller-marked component of primitive $k$-differentials whose marked quotient has
positive Teichm\"uller dimension. Assume that the intermediate degree-$d$ cover has genus at least two. The intermediate canonical
degree-$d$ cover $\pi_d\colon Y \to C$ carries an $\ell$-differential $\eta$ with
\[
 \pi_d^*\xi = \eta^d.
\]
The canonical degree-$\ell$ cover of $\eta$ is the original connected canonical degree-$k$ cover, viewed over $Y$; in particular,
$\eta$ is primitive. The proof of \cref{prop:fixed-component}, with $d$ in place of the deck-group
order and $\eta$ in place of the Abelian differential, identifies $\connC$ with a connected component of the $\Z / d\Z$-fixed
locus in the corresponding Teichm\"uller-marked projectivized stratum of $\ell$-differentials. Hence, if every connected
cover of $\connC$ has nonzero reduced $\Fp$-homology, the orbifold universal cover of the resulting projectivized $\ell$-differential
component is not $\Fp$-acyclic, and its higher homotopy groups contain $p$-torsion in infinitely many degrees.
For intermediate covers, see also \cite[\S5]{ChenGendron22}.
\end{remark}

\subsection{A numerical criterion in genus one}
\begin{proof}[Proof of \cref{thm:intro-numeric}]
The gcd condition implies that every $k$-differential with signature $\mu$ is primitive, hence
has connected canonical cover by \cite[Proposition~2.4]{BCGGM19}. It also implies that the cover is ramified.
The total ramification over the torus is positive and even, so the covering curve has genus at least two.
The signature has at least five entries, so the marked torus is stable.
Choose a marked component $\connC$ over the given component.
By \cref{prop:cover-stable}, every connected cover of $\connC$ has nonzero reduced $\Fp$-homology.
The result follows from \cref{thm:transfer} and \cref{cor:homotopy}.
\end{proof}

\section{Applications}\label{sec:applications}

We first consider holomorphic and meromorphic Abelian strata, followed by quadratic differentials and stability conditions.
The last two subsections concern nonvarying holomorphic components and their relation to curve singularities.
In each example the base curve has genus one. We compute the genus and orders upstairs from \labelcref{eq:genus}.
Unless otherwise stated, we consider the component containing these covers.

\subsection{Holomorphic Abelian strata}\label{subsec:holomorphic-app}
For $g \ge 3$, take $k = 2$ and the genus-one quadratic signature
\begin{equation}\label{eq:principal-source}
 \mu = (2^{g - 1};-1^{2g - 2}).
\end{equation}
The cover is branched at the $2g - 2$ simple poles, while each double zero lifts to two simple zeros. It therefore has genus $g$ and
Abelian signature $(1^{2g - 2})$. The gcd condition holds, and there are at least four poles downstairs. \Cref{thm:intro-numeric} proves
\cref{thm:intro-principal}, giving counterexamples to the original holomorphic $K(\pi, 1)$ conjecture in every genus $g \ge 3$.

Replacing the double zeros in \labelcref{eq:principal-source} by positive even orders gives the following extension.
\begin{corollary}\label{cor:paired}
If $g \ge 3$ and $m_1, \ldots, m_s$ are positive integers with $\sum_i m_i = g - 1$, then the projectivized stratum
\[
 \PH_g(m_1,m_1,\ldots,m_s,m_s)
\]
has at least one connected component whose orbifold universal cover has nonzero reduced $\F_2$-homology and whose
higher homotopy groups contain $\Z / 2\Z$ in infinitely many degrees.
\end{corollary}

The same idea also allows unpaired zeros of even order.
\begin{corollary}\label{cor:odd-even}
Let $g \ge 4$ and let $\kappa$ be a partition of $2g - 2$ into positive integers in which every odd entry occurs with
even multiplicity. Then at least one connected component of $\PH_g(\kappa)$ has a non-$\F_2$-acyclic orbifold universal cover.
In particular, it is not an orbifold $K(\pi, 1)$.
\end{corollary}
\begin{proof}
Pair equal entries as far as possible, leaving distinct even entries. We may write
\[
 \kappa = (m_1,m_1,\ldots,m_r,m_r,2c_1,\ldots,2c_t),
\]
with distinct positive $c_j$. Consider
\begin{gather*}
 \mu = (2m_1,\ldots,2m_r,2c_1 - 1,\ldots,2c_t - 1;-1^b),\\
 b = 2g - 2 - t.
\end{gather*}
The canonical double cover has signature $\kappa$. Since $\sum_i m_i + \sum_j c_j = g - 1$ and
$\sum_j c_j \ge t(t + 1) / 2$, we have $t \le g - 2$ when $g \ge 4$, hence $b \ge g \ge 4$. The simple poles of $\mu$
give the gcd condition, so \cref{thm:intro-numeric} applies.
\end{proof}

Higher-degree covers give further examples.
For instance, the genus-one cubic signature $(3, 3, 3, 1;-2^5)$ produces the holomorphic
Abelian signature $(3, 1^9)$ in genus seven.
The corresponding component has a non-$\F_3$-acyclic orbifold universal cover.

\subsection{Meromorphic Abelian strata}\label{subsec:meromorphic-app}
For meromorphic Abelian differentials, the construction gives further principal strata, including examples with a
single even-order pole or with two poles of the same order.

\begin{corollary}\label{cor:meromorphic-principal}
Let $g \ge 3$, and let $n_1, \ldots, n_t$ be positive integers, with $t \ge 1$. Suppose that, after reordering, $n_1, \ldots, n_r$
are even for some $0 \le r \le \min\{t, 2g - 2\}$, and the remaining orders occur in equal pairs. Then every connected component of
\[
 \PH_g(1^{2g - 2 + \sum_{i = 1}^{t}n_i};-n_1,\ldots,-n_t)
\]
has nonzero reduced $\F_2$-homology in its orbifold universal cover, and infinitely many of the higher homotopy groups contain $2$-torsion.
In particular, it is not an orbifold $K(\pi, 1)$.
\end{corollary}
\begin{proof}
Write the paired orders as $n_{r + 2j - 1} = n_{r + 2j} = b_j$ for $1 \le j \le q$, so that
$t = r + 2q$ and $\sum_{i = 1}^{t}n_i$ is even. Set $a = g - 1 + \tfrac12\sum_{i = 1}^{t}n_i$ and $b = 2g - 2 - r$. The genus-one quadratic signature
\begin{equation}\label{eq:meromorphic-principal-source}
 \mu = (2^a;-1^b,-(n_1 + 1),\ldots,-(n_r + 1),-2b_1,\ldots,-2b_q)
\end{equation}
has total order zero and exactly $b + r = 2g - 2$ odd-order poles. Its canonical double cover has genus $g$. A double zero gives two simple zeros;
a pole of order $-(n_i + 1)$ gives one pole of order $-n_i$; and a pole of order $-2b_j$ gives two poles of order $-b_j$.
Each simple downstairs pole lifts to a regular point.
The resulting Abelian signature is the one in the statement.

There are at least \(2g - 2 \ge 4\) downstairs poles. If \(\gcd(\mu) = 1\), \cref{thm:intro-numeric} applies.
Otherwise, let \(c = \gcd(\mu)\) and restrict to the nonempty union of components on which the divisor
divided by \(c\) is principal. Via divisors, the corresponding marked components are identified with those of signature \(\mu / c\),
so \cref{prop:cover-stable} applies. Since \(\mu\) has odd entries, the quadratic differentials are primitive, and the
conclusion follows from \cref{thm:transfer} and \cref{cor:homotopy}.

By Boissy's connected-component classification \cite[Theorem~1.2]{Boissy2015}, the resulting meromorphic Abelian stratum is
connected after forgetting labels: the signature has simple zeros and is neither of hyperelliptic type nor of even type.
Permuting labels acts transitively on the labeled connected components, so the assertion holds for each of them.
\end{proof}

For example, a single even pole gives $\PH_g(1^{2g - 2 + t};-t)$ for every even $t \ge 2$, and two equal poles of order
$t$ give $\PH_g(1^{2g - 2 + 2t};-t, -t)$ for every $t \ge 1$. For a cubic example, take the genus-one
signature $(1^4;-4)$. Its canonical cover has genus six and Abelian signature $(3^4;-2)$. The orbifold universal cover of the
corresponding projectivized component is not $\F_3$-acyclic.

\subsection{Quadratic strata and stability conditions}\label{subsec:quadratic}
\Cref{rem:intermediate-cover} also produces strata of quadratic differentials in higher genus. We first consider poles of order at least three, for which the Bridgeland--Smith correspondence gives applications to stability conditions.

\subsubsection{Higher-order poles and stability conditions}
Let $g \ge 3$ and let $t \ge 3$ be odd.
Take $k = 4$, $d = 2$, and $\ell = 2$ in \cref{rem:intermediate-cover}, starting with the
genus-one fourth-order signature
\begin{equation}\label{eq:quadratic-high-source}
 \mu_{g,t} = (2^{g + (t - 1) / 2};-(t + 2),-1^{2g - 3}).
\end{equation}
It has total order zero and gcd one, and its $g + (t - 1) / 2 \ge 4$ zeros satisfy the numerical condition.
The intermediate double cover $Y \to E$ is branched at the $2g - 2$ odd-order poles, so $Y$ has genus $g$.
Under this cover, a point of order $2$ has two preimages where the induced quadratic differential $\eta$ has order $1$;
a point of order $-1$ gives one simple zero; and the point of order $-(t + 2)$ gives a single pole of order $-t$. Thus
\begin{equation}\label{eq:quadratic-high-target}
 \eta \in \cQ_g(1^{4g - 4 + t};-t).
\end{equation}
Its simple zeros make $\eta$ primitive. All conditions in \cref{rem:intermediate-cover} hold.

\begin{corollary}\label{cor:quadratic-high}
For every $g \ge 3$ and odd $t \ge 3$, the projectivized stratum
\[
 \PQ_g(1^{4g - 4 + t};-t)
\]
is not an orbifold $K(\pi, 1)$. Its orbifold universal cover has nonzero reduced $\F_2$-homology, and its higher
homotopy groups contain $\Z / 2\Z$ in infinitely many degrees.
\end{corollary}
\begin{proof}
\Cref{rem:intermediate-cover} proves the conclusion for the connected component containing the intermediate covers of \labelcref{eq:quadratic-high-source}. With the zeros unordered and the polar type fixed, the stratum is connected by \cite[Proposition~2.4]{BridgelandSmith2015}. Permuting the labels acts transitively on the components of the labeled stratum, so the conclusion holds on each component.
\end{proof}

For this polar type, the corresponding marked surface $\mathbf S$ of \cite[\S1.5]{BridgelandSmith2015} has genus $g$ and one boundary
component with $t - 2$ marked points.
The orbifold $\operatorname{Quad}(\mathbf{S})$ of \cite[Theorem~1.3]{BridgelandSmith2015} is the corresponding unprojectivized quadratic
stratum with its simple zeros unordered. Forgetting the labels of the zeros is a finite orbifold
covering, so it does not affect higher orbifold homotopy groups.
By \cite{KQ20}, its universal cover is given by the distinguished component $\on{Stab}^\circ$ of the space of stability
conditions on the 3-Calabi-Yau category $\mathcal D_3(\mathbf S)$ associated to $\mathbf S$.
In particular, $\on{Stab}^\circ$ has the same higher homotopy groups as the unprojectivized quadratic stratum.

\begin{corollary}\label{cor:stability}
For $g \ge 3$ and odd $t \ge 3$, let $\mathbf S$ be a genus-$g$ marked bordered surface with one boundary
component and $t - 2$ marked points. Then the distinguished component $\on{Stab}^\circ\mathcal D_3(\mathbf S)$
of the Bridgeland stability space is not a $K(\pi, 1)$. Its higher homotopy groups contain $\Z / 2\Z$ in infinitely many degrees.
\end{corollary}
\begin{proof}
The $\C^*$-bundle from the unprojectivized stratum to its projectivization induces isomorphisms on $\pi_j$ for $j \ge 3$.
An orbifold covering induces isomorphisms on $\pi_j$ for $j \ge 2$. Thus the higher homotopy groups of the stability
component contain $2$-torsion in infinitely many degrees.
\end{proof}

In particular, the simplest case $t = 3$ gives $\PQ_g(1^{4g - 1};-3)$ and stability conditions
on a genus-$g$ surface with one boundary containing one marked point. One can also obtain strata with several higher-order poles,
including even orders: for $g \ge 3$, $b \ge 3$, and $t \ge 1$, the genus-one fourth-order signature
\[
 (2^{g - 1 + bt};-1^{2g - 2},-(2b)^t)
\]
yields $\PQ_g(1^{4g - 4 + 2bt};-b^{2t})$, again with simple zeros and with poles of order at least three. The same conclusions follow.

\subsubsection{Quadratic strata with at worst simple poles}
The method also applies when the resulting quadratic differentials have only simple poles, or no poles at all.
The genus-one fourth-order signature
\begin{equation}\label{eq:quad-source}
 (2^{g - 1 + t};-1^{2g - 2},-2^t)\qquad (g \ge 3,\ t \ge 0),
\end{equation}
has total order zero, gcd one, and at least four poles. Its intermediate degree-two cover has genus $g$ and
carries a primitive quadratic differential of signature
\begin{equation}\label{eq:quad-upstairs}
 (1^{4g - 4 + 2t};-1^{2t}).
\end{equation}

\begin{corollary}\label{cor:quadratic-simple}
For every $g \ge 3$ and $t \ge 0$, the connected component of $\PQ_g(1^{4g - 4 + 2t};-1^{2t})$ containing these
intermediate covers is not an orbifold $K(\pi, 1)$.
Its orbifold universal cover has nonzero reduced $\F_2$-homology and its higher homotopy groups contain $\Z / 2\Z$ in infinitely many degrees.
\end{corollary}

The case $t = 0$ gives the principal holomorphic quadratic stratum.
As another example, the source $(4;-1^4)$ gives a genus-three quadratic differential of signature $(2, 2, 1^4)$, with the same conclusion
for the component containing its intermediate covers.

By the correspondence of \cite[Theorem 5.3]{HaidenKatzarkovKontsevich2017}, the same non-$K(\pi, 1)$ conclusion holds for the
distinguished component of the space of stability conditions on the topological Fukaya category associated to the corresponding surface.

\subsection{Nonvarying holomorphic strata}\label{subsec:nonvarying}
\Cref{thm:intro-numeric} applies to the following seven known nonvarying holomorphic Abelian components. The list uses the nonvarying results of \cite{ChenMoller2012, YuZuo2013, ChenYu}; all examples arise as canonical double covers, so $k = 2$ throughout.

\begin{equation}\label{eq:nonvarying-table}
\begin{array}{l|l|l}
\text{upstairs component}&k&\text{genus-one source }\mu\\\hline
\PH_3(2,2)^{\odd}&2&(4;-1^4)\\
\PH_4(6)^{\odd}&2&(5;-1^5)\\
\PH_4(4,2)^{\odd}&2&(3,1;-1^4)\\
\PH_4(3,3)^{\mathrm{nonhyp}}&2&(6;-1^6)\\
\PH_4(2,2,2)^{\odd}&2&(4,1;-1^5)\\
\PH_5(8)^{\mathrm{even}}&2&(7;-1^7)\\
\PH_5(6,2)^{\odd}&2&(5,1;-1^6).
\end{array}
\end{equation}
Each genus-one signature in the right-hand column of \labelcref{eq:nonvarying-table} has gcd one and
at least four poles. Formula \labelcref{eq:genus} gives the upstairs genus and zero orders, and the
spin parities of the five odd-spin components follow from \cite[Theorem~1.2]{Lanneau2004}. The involution associated
to $(6;-1^6)$ has an elliptic quotient and six fixed points. On a hyperelliptic genus-four curve, however, an involution other than
the hyperelliptic involution has at most four fixed points. Thus the canonical covers of this signature lie in $\PH_4(3, 3)^{\mathrm{nonhyp}}$.

For the signature $(7;-1^7)$, we compute the spin parity of the canonical cover directly.
Let $z$ be the unique zero upstairs and $P$ its image on the elliptic quotient. If $\pi\colon C \to E$ is the
double cover and $\pi_*\cO_C = \cO_E \oplus L^{-1}$, then $\deg L = 4$ and $\cO_C(4z) = \pi^*\cO_E(2P)$. Therefore
\[
 h^0(C,\cO_C(4z))
 =h^0(E,\cO_E(2P))
 +h^0(E,\cO_E(2P) \otimes L^{-1}) = 2,
\]
so the theta characteristic is even. This identifies the component as $\PH_5(8)^{\mathrm{even}}$, which is nonvarying by
\cite[Theorem~1.3]{ChenMoller2012}. By the numerical criterion, all seven components listed in
\labelcref{eq:nonvarying-table} are not orbifold $K(\pi, 1)$ spaces. Moreover, for each of them
the orbifold universal cover has nonzero reduced $\F_2$-homology and infinitely many of the higher homotopy groups contain $2$-torsion.

\subsection{Deformation spaces of curve singularities}\label{subsec:singularities}
Chen and Yu \cite[\S1.3]{ChenYu} associate four of the components in \labelcref{eq:nonvarying-table} with the following simple space-curve singularities
\[
\begin{array}{l|l}
\text{holomorphic component}&\text{singularity}\\\hline
\PH_3(2,2)^{\odd}&T_7\\
\PH_4(6)^{\odd}&W_8\\
\PH_4(3,3)^{\mathrm{nonhyp}}&Z_9\\
\PH_5(8)^{\mathrm{even}}&Z_{10}.
\end{array}
\]
These are quasihomogeneous isolated complete intersection curve singularities; see \cite{Stevens2015, ChenYu}.
The last is the monomial unibranch singularity with semigroup $\langle4, 6, 7\rangle$, defined by
\[
 Z_{10}\colon\;
 \begin{cases}
   y^2 - x^3 = 0,\\
   z^2 - x^2y = 0.
 \end{cases}
\]
The miniversal deformation base of a quasihomogeneous isolated complete intersection curve singularity is smooth of dimension
$\tau = \mu$ \cite[Theorems~7.1.22 and 7.2.26]{Greuel2020}; see also \cite[Remark~2.4]{ChenYu}.
For the four singularities above, the Milnor numbers $7, 8, 9, 10$ equal the dimensions $2g + n - 1$ of the
corresponding unprojectivized strata, where $n$ is the number of marked zeros.
By \cite[Theorem~2.6(iv)]{ChenYu}, the corresponding projectivized strata are identified with the projectivized negatively graded smoothing loci.
Passing to the unprojectivized spaces, these loci have dimension $2g + n - 1$ as well.
Since the negatively graded base is a
linear subspace of the smooth miniversal base, equality of dimensions forces the two bases to coincide. Thus the smoothing locus is
the full discriminant complement; the weighted $\mathbb G_m$-quotient preserves higher homotopy
groups in degrees at least three (in the orbifold sense for the quotient). We obtain the following.

\begin{corollary}\label{cor:singularities}
The discriminant complements in the miniversal deformation spaces of the curve singularities $T_7$, $W_8$, $Z_9$, and $Z_{10}$ are
not $K(\pi, 1)$ spaces. Their higher homotopy groups contain $\Z / 2\Z$ in infinitely many degrees.
\end{corollary}

These examples disprove the conjectured asphericity of discriminant complements discussed in \cref{sec:intro}.

\addtocontents{toc}{\protect\addvspace{12pt}}

\end{document}